\documentclass[11pt,reqno]{amsart}
\usepackage[a4paper,margin=29mm,headheight=14pt,headsep=7mm]{geometry}
\usepackage{amssymb,mathtools,xcolor}
\definecolor{navy}{RGB}{15,64,104}
\usepackage[bookmarksnumbered,colorlinks,linkcolor=navy,citecolor=navy,urlcolor=navy]{hyperref}
\usepackage[expansion=false]{microtype}
\hypersetup{pdfauthor={Shirali Kadyrov},pdftitle={Nonconcentration for circle endomorphisms and lacunary Kazhdan sets},pdfsubject={Invariant measures on the circle, rational approximation, and Kazhdan sets in the integers}}
\newtheorem{theorem}{Theorem}[section]
\newtheorem{lemma}[theorem]{Lemma}
\newtheorem{proposition}[theorem]{Proposition}
\newtheorem{corollary}[theorem]{Corollary}
\theoremstyle{remark}\newtheorem{remark}[theorem]{Remark}
\newcommand{\Q}{\mathbb Q}
\newcommand{\Qa}{\overline{\mathbb Q}}
\newcommand{\Z}{\mathbb Z}
\newcommand{\R}{\mathbb R}
\newcommand{\T}{\mathbb T}
\newcommand{\PP}{\mathbb P}
\newcommand{\hs}{h_2}
\newcommand{\ind}{\operatorname{ind}}
\newcommand{\Sym}{\operatorname{Sym}}

\numberwithin{equation}{section}
\allowdisplaybreaks[2]

\title[Circle endomorphisms and lacunary Kazhdan sets]{Nonconcentration for circle endomorphisms\\ and lacunary Kazhdan sets}
\author{Shirali Kadyrov}
\address{College of Humanities and Sciences, Ajman University, Ajman, UAE}
\date{31 December 2026}
\keywords{Circle endomorphisms, invariant measures, Kazhdan sets, rational approximation, digit patterns}
\begin{document}
\begin{abstract}
Let $g_1,\ldots,g_d$ be multiplicatively independent integers greater than one. For $d\ge5$ we prove that
\[
 \mu\{x:0<\|x\|<r\}\longrightarrow0\qquad(r\downarrow0)
\]
uniformly over all Borel probability measures $\mu$ on the circle invariant under multiplication by each $g_i$. Here $\|x\|$ denotes the distance to the nearest integer. If $\mu$ is ergodic for the semigroup action and its natural extension is distal, then $\mu$ has finite support.

The semigroup generated by any six distinct primes contains a Hadamard lacunary sequence $(n_k)$ for which
\[
 \liminf_{N\to\infty}\frac1N\sum_{k=1}^N\|U^{n_k}v-v\|^2\ge\rho>0
\]
with the same $\rho$ for every unitary operator $U$ without nonzero fixed vectors and every unit vector $v$. Thus $\{n_k:k\ge k_0\}$ is a Kazhdan set in $\mathbb Z$ for every $k_0\ge1$. For each $\lambda>1$ sufficiently close to one, we can choose exactly one term in each interval $[\lambda^j,\lambda^{j+1})$ for all sufficiently large integers $j$.

Both results follow from a bound on the number of dyadic scales at which a real number admits many close rational approximations with denominators supported on a fixed set of primes. For $d\ge5$ we also study the base-$g_1$ digits of $a g_2^{v_2}\cdots g_d^{v_d}$, where $a$ is a positive integer and $0\le v_i<H$. Given a finite word and $\delta>0$, there is a $c>0$ such that, for all large $H$, the word occurs at least $cH$ times for at least a proportion $1-\delta$ of the exponent vectors, uniformly in $a$.
\end{abstract}
\maketitle

\section{Introduction}\label{sec:intro}

\subsection{Two questions concerning the same set of integers}
Let $\T=\R/\Z$ be the circle, with addition modulo one. A point is called rational if it has a representative in $\Q$. Write $T_a x=ax$ for $a\in\Z$ and $\|x\|=\min_{m\in\Z}|x-m|$, where on the right we take any real representative of $x$. Consider the set
\[
 \mathcal F=\{2^i3^j:i,j\in\Z_{\ge0}\}.
\]
Furstenberg proved that $\{nx:n\in\mathcal F\}$ is dense in $\T$ for every irrational $x$ \cite[Theorem IV.1]{Fur}. We begin with two questions. In the first, the integers in $\mathcal F$ act on the circle by multiplication. In the second, they specify a set of powers of one unitary operator.

A Borel probability measure $\mu$ on $\T$ is invariant under $T_a$ if $\mu(T_a^{-1}E)=\mu(E)$ for every Borel set $E$. Suppose that $\mu$ is invariant under each of several maps. We say that $\mu$ is \emph{ergodic for the semigroup action} if every measurable set $E$ satisfying $T_a^{-1}E=E$ modulo $\mu$ for each generator $T_a$ has measure zero or one.

Write $m_{\T}$ for normalized Lebesgue measure, the Haar probability measure on $\T$. We write $\mu\{x\}$ for $\mu(\{x\})$ and $\delta_x$ for the unit point mass at $x$. We call $\mu$ \emph{nonatomic} if $\mu\{x\}=0$ for every $x\in\T$.

\smallskip\noindent
\textsc{Furstenberg's measure conjecture.}
\emph{Suppose that a Borel probability measure $\mu$ on $\T$ is invariant under $T_2$ and $T_3$ and ergodic for the semigroup they generate. Must $\mu$ be either $m_{\T}$ or the uniform measure on a finite orbit?}

\smallskip
Recall that $\Lambda\subset\Z$ is a Kazhdan set if there is a $\kappa>0$ such that for each unitary operator $U$ on a complex Hilbert space with no nonzero fixed vector, and each unit vector $v$,
\[
                 \sup_{n\in\Lambda}\|U^nv-v\|\ge\kappa.
\]
A fixed vector is a vector $w$ with $Uw=w$. In this display $\|\cdot\|$ denotes the Hilbert space norm.

\smallskip\noindent
\textsc{Question of Badea and Grivaux} \cite[Question 6.1]{BG}.
\emph{Is $\mathcal F$ a Kazhdan set in $\Z$?}

\smallskip
To relate the two questions, let $U$ and $v$ be as in the definition of a Kazhdan set. By the spectral theorem there is a Borel probability measure $\sigma$ on $\T$ such that
\begin{equation}\label{eq:spectral}
 \|U^nv-v\|^2
 =\int_{\T}|e^{2\pi inx}-1|^2\,d\sigma(x)
 =2(1-\Re\widehat\sigma(n)),\qquad
 \widehat\sigma(n)=\int_{\T}e^{2\pi inx}\,d\sigma(x).
\end{equation}
The absence of nonzero fixed vectors gives $\sigma\{0\}=0$. Conversely, for any Borel probability measure $\sigma$ with $\sigma\{0\}=0$, take $U$ to be multiplication by $e^{2\pi ix}$ on $L^2(\sigma)$ and $v=1$. Then $U$ has no nonzero fixed vector and the spectral measure of $v$ is $\sigma$. Since
\[
 16\|t\|^2\le |e^{2\pi it}-1|^2\le 4\pi^2\|t\|^2,
\]
the Kazhdan question asks for a positive lower bound on $\sup_{n\in\mathcal F}\int\|nx\|^2\,d\sigma(x)$, uniform in such $\sigma$. For invariant measures all the integrals in the supremum agree.

For comparison, consider the single map $T_2$. Let $\mu$ be the uniform measure on the orbit of $1/(2^k-1)$, where $k\ge2$. The orbit has exactly $k$ points, since it returns after $k$ steps and $0<2^j-1<2^k-1$ for $0<j<k$. Hence
\[
 \int\|x\|^2\,d\mu(x)\le
 \frac{1}{k}\sum_{j=0}^{k-1}\frac{4^j}{(2^k-1)^2}
 =\frac{2^k+1}{3k(2^k-1)}\qquad(k\ge2).
\]
This upper bound tends to zero with $k$. For each fixed probability measure $\mu$ with $\mu\{0\}=0$, the integral of $\|x\|^2$ is positive. The difficulty for $\mathcal F$ is to obtain a single positive lower bound valid even on finite orbits of arbitrarily large cardinality. The conjectured classification alone gives no such estimate.

\subsection{Earlier results}
Rudolph \cite{Rudolph} established the positive-entropy case of the measure conjecture. Johnson \cite{Johnson} treated nonlacunary multiplicative semigroups. For the semigroups of independent multipliers considered below, an invariant probability measure is Haar measure if it is ergodic for the semigroup action and one multiplier has positive entropy. One can also start with a measure invariant under a single map and ask how the orbit of a typical point is distributed under a second map. Lyons \cite{Lyons} studied such distribution questions under mixing assumptions. Host \cite{Host} proved normality in a relatively prime base for almost every point with respect to an ergodic invariant probability measure of positive entropy. Here normality in base $b$ means equidistribution of the sequence $(b^j x)_{j\ge0}$ modulo one. Hochman and Shmerkin \cite[Theorem 1.10]{HS} obtained this conclusion for multiplicatively independent integer bases. Hochman \cite{Hochman} proved density of the second orbit even for nonatomic invariant measures of zero entropy. For our application to words the distinction between density and equidistribution is important. If a limiting measure is invariant under the second map, avoidance of an open interval by almost all of its orbits can be tested using density alone.

Einsiedler and Fish \cite[Theorem 1.2]{Fish} obtained the Haar or finite support alternative without an entropy assumption when the multiplicative semigroup $\Gamma$ satisfies
\[
       \liminf_{N\to\infty}\frac{\log\#(\Gamma\cap[1,N])}{\log N}>0.
\]
Kadyrov and Shynarbek \cite[Theorem 1.2]{KS} obtain the same conclusion under a weaker hypothesis. It suffices that, for some $\alpha>0$ and all sufficiently large $N$, there be a set $A_N\subset\{1,\ldots,N\}$ of at least $N^\alpha$ integers such that
\[
 \frac{a}{a'}\in\Gamma/\Gamma
 :=\{s/t:s,t\in\Gamma\}\qquad(a,a'\in A_N).
\]
The growth condition of Einsiedler and Fish gives such a set by taking $A_N=\Gamma\cap[1,N]$.

Neither criterion applies to a finitely generated semigroup. To see this, for a tuple $g=(g_1,\ldots,g_d)$ of integers greater than one put
\[
 \Gamma(g)=\left\{\prod_{i=1}^d g_i^{v_i}:v\in\Z_{\ge0}^d\right\}.
\]
Let $\mathcal P$ be the \emph{prime support} of $g$, that is, the set of primes dividing at least one $g_i$. If $A_N$ satisfies the ratio condition for $\Gamma(g)$, then all its elements have the same exponent at every prime outside $\mathcal P$. Thus an element of $A_N$ is determined by its exponents at the primes in $\mathcal P$. For $p\in\mathcal P$ this exponent is at most $\log N/\log p$, so $|A_N|\le\prod_{p\in\mathcal P}(1+\log N/\log p)$. For fixed $g$ this bound is $o(N^\alpha)$ for every $\alpha>0$.

Badea and Grivaux \cite{BGsets} gave criteria for Kazhdan sets in terms of equidistribution and unitary representations. In \cite[Theorem 2.1]{BG} they constructed, for every finite tuple $g$, a nonatomic probability measure $\sigma$ with $\inf_{n\in\Gamma(g)}|\widehat\sigma(n)|>0$. For $\mathcal F$ their Theorem 2.2 allows a lower bound arbitrarily close to $1/2$ from below. By \eqref{eq:spectral}, the question about Kazhdan sets concerns a uniform separation from $1$. Badea, Grivaux and Matheron \cite[Questions 6.1 and 6.2]{BGM} ask in succession whether the increasing enumeration of $\mathcal F$ is a rigidity sequence and whether it is a Kazhdan sequence. Here a rigidity sequence for a transformation $R$ is a sequence $(m_j)$ for which $\|f\circ R^{m_j}-f\|_2\to0$ for every square integrable $f$. The question is whether a nontrivial invertible, weakly mixing, probability-preserving transformation $R$ can have this property. In \cite[Theorem 3.16]{BGM} the authors construct random Kazhdan sets $\Lambda$ under hypotheses which include $\mathbb E\#(\Lambda\cap[1,N])/\log N\to\infty$. We will construct a sequence inside a prescribed semigroup for which $\#(\Lambda\cap[1,N])=O(\log N)$. One cannot require every irrational orbit along a lacunary sequence to be dense. The Diophantine estimates of Peres and Schlag \cite{PS} give points whose multiples along such a sequence stay away from zero.

A third question concerns digits. If the base is $b\ge2$, the last $j$ digits of an integer $n$ determine the fractional part of $n/b^j$. Equal digits in a long interval of positions force many of these fractions to lie near one of the numbers $a/(b-1)$, $0\le a<b$. Multiplication by $b-1$ brings all these numbers to zero on $\T$. Senge and Straus \cite{SS} proved finiteness for integers with bounded digit sums in two multiplicatively independent bases. Stewart \cite{Stewart} gave an effective lower bound for simultaneous digit counts. In a different direction, the preprint of Liu \cite{Liu} studies the total number of binary digit changes in the first $m$ powers of three. The online notes \cite{DavisA,DavisB} present estimates for digit changes along powers of a single integer, including a density-one estimate for multiplicatively independent bases. Their association of a rational number to a long constant run, and their comparison of the absolute values of differences at the real and prime places, motivate the construction below. None of the estimates from those notes is used as an input.

Our arithmetic argument belongs to the theory of simultaneous approximation by linear forms. The Subspace Theorem of Schmidt \cite{Schmidt} and its $p$-adic extension by Schlickewei \cite{Schlickewei} give exceptional subspaces for fixed systems of forms. Faltings' product theorem \cite{Faltings}, the method of Faltings and W\"ustholz \cite{FW} and Evertse's explicit estimates \cite{Evertse} give the geometric framework for our proof. Evertse and Ferretti \cite[Theorems 3.1 and 3.3]{EFer} give quantitative estimates on the number of subspaces and on intervals of heights. Our counting problem allows the real number being approximated, the number of variables, the forms and the weights to change with the scale. We need an exceptional set of scales common to all these choices. Sections~\ref{sec:scales}--\ref{sec:reduce} give the argument for that purpose.

\subsection{Main results}
We call $g_1,\ldots,g_d$ multiplicatively independent if $\prod_i g_i^{v_i}=1$ for $v\in\Z^d$ implies $v=0$. Common prime factors are allowed. For instance $6,10,14,22,26$ are independent, as one sees by considering divisibility by $3,5,7,11,13$ in turn. Write $\mathcal M(g)$ for the set of Borel probability measures on $\T$ invariant under all the $T_{g_i}$. We use weak convergence of measures, that is, convergence of their integrals against every continuous function.

\begin{theorem}\label{thm:gap}
Suppose $d\ge5$ and the $g_i$ are multiplicatively independent. Then
\begin{equation}\label{eq:gap}
 \omega_g(r):=\sup_{\mu\in\mathcal M(g)}
       \mu\{x:0<\|x\|<r\}\longrightarrow0\qquad(r\downarrow0).
\end{equation}
\end{theorem}

For each fixed $\mu$, the sets $\{x:0<\|x\|<r\}$ decrease to the empty set as $r\downarrow0$. Theorem~\ref{thm:gap} gives a single choice of $r$ for all $\mu\in\mathcal M(g)$ at any prescribed error, even when $\mu$ has an atom at zero.

\begin{corollary}\label{cor:energy}
Under the hypotheses of Theorem~\ref{thm:gap} there is a $c_g>0$ such that
\begin{equation}\label{eq:energy}
 \int\|x\|^2\,d\mu(x)\ge c_g(1-\mu\{0\})\qquad(\mu\in\mathcal M(g)).
\end{equation}
If $\mu\in\mathcal M(g)$ is nonatomic then $\sup_{a\in\Z\setminus\{0\}}|\widehat\mu(a)|^2\le1-8c_g$.
\end{corollary}
\begin{proof}
Subtract the invariant measure $\mu\{0\}\delta_0$ and normalize the remainder if it is nonzero. Take $r$ with $\omega_g(r)\le1/2$. The normalized measure assigns mass at least $1/2$ to $\{\|x\|\ge r\}$. This gives \eqref{eq:energy} with $c_g=r^2/2$. If $X,X'$ are independent with common nonatomic distribution $\mu$, then $a(X-X')$ has a nonatomic invariant distribution for every $a\ne0$. Apply \eqref{eq:energy} to this law and use $1-\cos(2\pi t)\ge8\|t\|^2$.
\end{proof}

\begin{corollary}\label{cor:limits}
Under the hypotheses of Theorem~\ref{thm:gap} the function on $\mathcal M(g)$ given by $\mu\mapsto\sum_x\mu\{x\}^2$ is continuous under weak convergence. In particular, the nonatomic measures in $\mathcal M(g)$ form a closed set. Every weak limit of invariant uniform measures on finite orbits whose cardinalities tend to infinity is nonatomic.
\end{corollary}
\begin{proof}
The sum is the probability that $X-X'=0$ for independent samples. For $r>0$ put $f_r(t)=\max(0,1-\|t\|/r)$. The law of $X-X'$ is invariant. Thus \eqref{eq:gap} gives
\[
 0\le \iint f_r(x-x')\,d\mu(x)\,d\mu(x')-\sum_x\mu\{x\}^2
 \le \omega_g(r).
\]
The integral depends continuously on $\mu$, since $f_r$ is continuous and bounded. The sum is therefore a uniform limit of continuous functions. For a uniform law on $m$ points the sum is $1/m$.
\end{proof}

In Section~\ref{sec:distal} we apply the same argument to pairs of dependent samples. We show that if $\mu\in\mathcal M(g)$ is ergodic for the semigroup action and its natural extension is distal, then $\mu$ is supported on a finite orbit. The definitions are given there. These arguments leave open whether every limit of the finite-orbit measures in Corollary~\ref{cor:limits} equals $m_{\T}$.

\begin{theorem}\label{thm:kaz}
Let $\Gamma$ be the semigroup generated by any six distinct primes. Given $0<\varepsilon<1$, there exist $\lambda_0>1$, $0<\tau<1$ and $\rho>0$ with the following property. For each $1<\lambda<\lambda_0$ one can choose an integer $j_0\ge0$ and a sequence $(n_k)_{k\ge1}$ in $\Gamma$ such that
\begin{equation}\label{eq:locations}
 \lambda^{j_0+k-1}\le n_k<\lambda^{j_0+k-\tau}
 \qquad (k\ge1)
\end{equation}
and, for all sufficiently large $N$,
\begin{equation}\label{eq:prefix}
 \inf_{\|x\|\ge\lambda^{-(1-\varepsilon)N}}
 \frac1N\sum_{k=1}^N |e^{2\pi i n_k x}-1|^2\ge\rho .
\end{equation}
In particular, for every $k_0\ge1$ the set $\{n_k:k\ge k_0\}$ is a Kazhdan set in $\Z$ with Kazhdan constant at least $\sqrt\rho$.
\end{theorem}

By \eqref{eq:locations} the sequence has exactly one term in each $[\lambda^j,\lambda^{j+1})$ for $j\ge j_0$, and
$\lambda^\tau<n_{k+1}/n_k<\lambda^{2-\tau}$. A uniform lower bound greater than one for the ratios is called Hadamard lacunarity. The exponent $1-\varepsilon$ in \eqref{eq:prefix} can be taken arbitrarily close to one. The endpoint fails by Remark~\ref{rem:endpoint}.

Since the Kazhdan property passes to supersets, the theorem answers the analogue of the question of Badea and Grivaux for six or more distinct primes. The proof uses six tuples of length five, obtained by omitting one prime at a time. No prime belongs to the support of every tuple. See Proposition~\ref{prop:families} for the more general statement. The case of $\mathcal F$ is not resolved here.

\begin{corollary}\label{cor:norigid}
Let $(n_j)$ and $\rho$ be as in Theorem~\ref{thm:kaz}. For a unitary operator $U$ without nonzero fixed vectors and any unit vector $v$,
\begin{equation}\label{eq:meanunitary}
 \liminf_{N\to\infty}\frac1N\sum_{j=1}^N\|U^{n_j}v-v\|^2\ge\rho .
\end{equation}
Deleting the terms whose indices belong to a set $I$ of lower density less than $\rho/4$ leaves a Kazhdan set.
For every probability measure $\sigma$ on $\T$,
\begin{equation}\label{eq:wiener}
 \limsup_{N\to\infty}\frac1N\sum_{j=1}^N|\widehat\sigma(n_j)|^2
 \le 1-\frac{\rho}{2}\left(1-\sum_x\sigma\{x\}^2\right).
\end{equation}
There is no probability measure $\sigma\ne\delta_0$ with $\widehat\sigma(n_j)\to1$. In particular the increasing enumeration of the semigroup is not a rigidity sequence for a nontrivial weakly mixing transformation.
\end{corollary}
\begin{proof}
Integrate the pointwise bound in \eqref{eq:prefix} on the indicated set against $\sigma$. Since these sets increase to $\T\setminus\{0\}$, we obtain
\[
 \liminf_{N\to\infty}\frac2N\sum_{j=1}^N(1-\Re\widehat\sigma(n_j))
 \ge\rho(1-\sigma\{0\}).
\]
This excludes convergence to one unless $\sigma=\delta_0$. Applied to the spectral measure in \eqref{eq:spectral}, it gives \eqref{eq:meanunitary}. Put $\beta=\liminf_{N\to\infty}\#(I\cap[1,N])/N$. Along a subsequence realizing this lower limit, the deleted summands contribute at most $4\beta+o(1)$ to the average since each displacement is at most two. Thus the squared supremum over the remaining terms is at least $\rho-4\beta$. For \eqref{eq:wiener} use instead the law of $X-X'$ for two independent variables of law $\sigma$. Its Fourier coefficients are $|\widehat\sigma(n)|^2$ and its mass at zero is $\sum_x\sigma\{x\}^2$.

Finally, for a weakly mixing invertible $R$ the Koopman operator $Uf=f\circ R$ on square integrable functions of mean zero is unitary and has no nonzero fixed vector. Rigidity along the increasing enumeration would imply rigidity along $(n_j)$, contradicting \eqref{eq:meanunitary} for any unit vector in this space.
\end{proof}

Inequality \eqref{eq:wiener} can be compared with Wiener's lemma, where the mean over all consecutive integers converges to $\sum_x\sigma\{x\}^2$. See Cuny, Eisner and Farkas \cite{CEF} for subsequences. For the sequences here an identity of this form is impossible. The nonatomic measure of \cite[Theorem 2.1]{BG} has Fourier coefficients bounded away from zero on the entire semigroup.

For a finite word $w$ in the alphabet $\{0,\ldots,b-1\}$ let $C_w(n)$ count its occurrences in the ordinary base-$b$ expansion of $n\ge1$, read from left to right without leading zeros. Overlaps are counted. For example $C_{11}(7)=2$ in base two.

\begin{theorem}\label{thm:digits}
Let $b,g_1,\ldots,g_l\ge2$ be multiplicatively independent, where $l\ge4$. For every fixed integer $k\ge1$ and every positive sequence $\eta_H\to0$,
\begin{equation}\label{eq:digitmain}
 \sup_{a\ge1}\frac{1}{H^l}
 \#\left\{v\in\{0,\ldots,H-1\}^l:
 \min_{|w|=k} C_w\left(a\prod_{i=1}^l g_i^{v_i}\right)\le\eta_H H\right\}
 \longrightarrow0 .
\end{equation}
Here $H$ and $a$ are integers and $|w|$ is the number of digits of $w$.
\end{theorem}

Equivalently, for each fixed $k$ and each $\delta>0$ there is a $c>0$ such that for all large $H$ at least a proportion $1-\delta$ of the products contain every word of length $k$ at least $cH$ times, uniformly in $a$. Failure would give a sequence of counterexamples with $c\downarrow0$. For instance one may take $b=2$ and $(g_1,\ldots,g_4)=(3,5,7,11)$. The constant may depend on $k$ and $\delta$. No limiting digit frequency is asserted.

Corollary~\ref{cor:prediction} gives a corresponding lower bound for prediction errors, even when a deterministic predictor with a fixed bound on its number of states is chosen separately for each integer. Corollary~\ref{cor:visits} concerns typical orbit segments of nonatomic invariant probability measures in arbitrary integer bases.

\subsection{Outline}
The arithmetic input is Proposition~\ref{prop:count}. At a scale $u$ we count reduced fractions $\xi$ whose denominator $q$ is supported on a fixed set of primes, with $\log q=O(Bu)$ and $-\log(q|y-\xi|)$ between $u$ and $2u$. The number is $O(B)$ outside $O(B^3\log B)$ dyadic scales, with a single exceptional set for all real $y$.

In Sections~\ref{sec:cells}--\ref{sec:digits} we deduce the three main theorems from this estimate. Each rational approximation determines a polytope in the box of exponents. The estimate bounds the total volume of the small polytopes. In the limit, the larger polytopes have summable projection areas, and their interior facets cannot have opposite outward normals. These facts allow us to characterize the sequences of boxes on which the average squared distance to zero tends to zero.

For the digit theorem, suppose that a positive proportion of the products contain too few occurrences of a given word. Hochman's density theorem then implies that a certain limiting measure gives full mass to the rational points. We apply the geometric argument to a suitable integer multiple of the products to rule out this possibility.

Sections~\ref{sec:scales}--\ref{sec:reduce} prove the arithmetic estimate. We assign a block of variables to each of several widely separated scales. The linear forms and their weights may vary from block to block. We adapt the product argument of Evertse \cite{Evertse} to separate the factors and bound the increase in height under successive intersections. To construct the auxiliary polynomial, we compare the dimensions of spaces defined by vanishing conditions on derivatives. We give greater weight to derivatives of lower order, with weights decreasing exponentially in the normalized order. This comparison yields a polynomial of small logarithmic height with a nonzero derivative of sufficiently low order at a suitable point. Finally, an affine rank argument produces the required linear forms from the rational approximations. At each place, the spans of the forms of weight at most $t$ increase with $t$. These nested subspaces are the filtrations used in the proof.

\smallskip\noindent\emph{Conventions.} Unsubscripted logarithms are to base two, including those in logarithmic heights. We use $\ln$ for the natural logarithm and $\exp$ for its inverse. For nonnegative functions, $F\ll G$ and $F=O(G)$ mean that $F\le C G$ with a constant independent of the varying parameters. We write $F=o(G)$ if $F/G\to0$. Implied constants may depend on the fixed multipliers or primes. All volumes in Euclidean space are Lebesgue measures in the indicated dimension.

\section{The arithmetic estimate}\label{sec:count}
Fix a nonempty finite set $\mathcal P$ of primes, put $k=|\mathcal P|$ and $S=\mathcal P\cup\{\infty\}$. A positive integer is supported on $\mathcal P$ if it has no prime factor outside $\mathcal P$. Write $\operatorname{ord}_p(q)$ for the exponent of $p$ in $q$. For a fraction $\xi$ in lowest terms with such a positive denominator $q$ define
\[
 z_p(\xi)=\operatorname{ord}_p(q)\log p,\qquad
 D_y(\xi)=-\log(q|y-\xi|).
\]
The quantity $D_y(\xi)$ records the gain in accuracy beyond $1/q$. Thus $D_y(\xi)=u$ means $|y-\xi|=2^{-u}/q$. We put $D_y(y)=+\infty$ for rational $y$. For integers $j\ge2$ set $u_j=2^j$. For an integer $B\ge2$ let $M_j(B)$ be the maximum over $y\in\R$ of the number of distinct such rationals satisfying, with $u=u_j$,
\begin{equation}\label{eq:approx}
 0\le z_p(\xi)\le Bu\quad(p\in\mathcal P),\qquad
 u\le D_y(\xi)<2u.
\end{equation}

\begin{proposition}\label{prop:count}
There is a constant $C$ depending only on $\mathcal P$ such that for all sufficiently large integers $B$,
\begin{equation}\label{eq:exc}
 \#\{j\ge2:M_j(B)>CB\}\ll_{\mathcal P} B^3\log B .
\end{equation}
\end{proposition}

We can cancel a common factor of the denominators while preserving the values of $D_y(\xi)$, provided we scale $y$ as well. If $n$ divides $q$, then $n\xi$ has reduced denominator $q/n$ and $D_{ny}(n\xi)=D_y(\xi)$. Thus when the logarithmic coordinates of the denominators belong to any one box of side $Bu$, the same bound $M_j(B)$ applies. In each coordinate divide out the least allowed prime power, or equivalently multiply all fractions and $y$ by the product of these powers.

A place in $S$ specifies one of the absolute values used to compare fractions. At $\infty$ we use the ordinary absolute value. At a prime $p$ we use $|a/b|_p=p^{\operatorname{ord}_p(b)-\operatorname{ord}_p(a)}$ for nonzero $a/b$ and $|0|_p=0$. A rational number is integral outside $S$ if its absolute value is at most one at every prime outside $\mathcal P$. Factoring numerator and denominator shows that for a nonzero rational $x$, the product of its absolute values over all places is one. Consequently $\prod_{v\in S}|x|_v\ge1$ for such an $x$ integral outside $S$.

We record the elementary separation used later. Put $s_0=|S|$ and
\[
 w_{\xi,p}=z_p(\xi)/u,\qquad w_{\xi,\infty}=\log|y-\xi|/u .
\]
The sum of these coordinates is $-D_y(\xi)/u\in(-2,-1]$. For distinct fractions the product formula for their difference, integral outside $S$, gives
\begin{equation}\label{eq:sep}
 \sum_{v\in S}\max(w_{\xi,v},w_{\xi',v})\ge-1/u .
\end{equation}
Here $|\xi|_p\le2^{z_p(\xi)}$ even when $p\nmid q$, and there is a factor two at infinity. The vectors have mutual sup distances at least $1/(2s_0)$, so $M_j(B)$ is finite. When $z_p=0$ the corresponding weight is a truncation of the actual logarithmic absolute value. We account for this in the rank argument of Section~\ref{sec:reduce}.

\section{Rational approximations in an exponent box}\label{sec:cells}
The elementary example below explains why rational approximations enter an orbit problem. Temporarily take the two multipliers $2,3$, and set $y=1/6+2^{-17}/6$. For $i,j\ge1$ the number $2^i3^j/6$ is an integer. It witnesses $\|2^i3^j y\|\le2^{-3}$ whenever
\[
            (i-1)+(j-1)\log 3\le14.
\]
In coordinates $(i,j\log 3)$ these inequalities cut out a triangle. Its two lower bounds on the coordinates come from the prime factors of the denominator $6$, while its upper bound on their sum comes from the error $|y-1/6|$. If a prime divides several generators, the corresponding lower bound involves several coordinates. We will use this observation in dimension $d\ge5$.

We assume Proposition~\ref{prop:count} until Section~\ref{sec:scales}. Fix a multiplicatively independent tuple $g=(g_1,\ldots,g_d)$ with $d\ge5$ and take $\mathcal P$ to be its prime support. The exponent box has dimension $d$ even when $k>d$. Keeping this distinction is important in the next count.

Put $h_i=\log g_i$, $h=\sum_i h_i$ and let $A$ be the $k$ by $d$ matrix
\[
 A_{pi}=\operatorname{ord}_p(g_i)\frac{\log p}{h_i}.
\]
Its entries are nonnegative and each column sums to one. The valuation matrix has full column rank over $\Q$ by multiplicative independence and hence over $\R$. Rescaling rows and columns shows that $A$ is injective. Write $Q=[0,1]^d$ and
\[
 \mathcal B_L=\{v\in\Z_{\ge0}^d:h_i v_i\le L\},\quad
 n(v)=\prod_i g_i^{v_i},\qquad w(v)=(h_i v_i/L)_{i=1}^d .
\]
The entry $A_{pi}$ is the fraction of $\log g_i$ contributed by the prime $p$. Multiplying it by $h_i v_i$ and summing over $i$ gives the $p$th entry of $LAw(v)$, namely $\operatorname{ord}_p(n(v))\log p$. We use $|w|_1=\sum_i |w_i|$.

\subsection{Counting the polytopes}
For $y\in\R$, $L>0$ and $T>1$ associate to a reduced fraction $\xi$ with denominator supported on $\mathcal P$ the closed polytope
\begin{equation}\label{eq:cell}
 C_\xi=\{w\in Q: LAw\ge z(\xi),\
             L|w|_1\le D_y(\xi)+|z(\xi)|_1-T\}.
\end{equation}
All vector inequalities are coordinatewise. Only finitely many polytopes $C_\xi$ are nonempty, since the denominator coordinates are bounded and $|y-\xi|\le2^{-T}$. We retain just these polytopes. To see that they are pairwise disjoint, suppose that $w$ belongs to two of them. The least common multiple of the two denominators is at most $2^{L|w|_1}$, so the corresponding fractions differ by at least $2^{-L|w|_1}$. Yet both lie within $2^{-T-L|w|_1}$ of $y$, which is impossible since $T>1$.

At any point of $C_\xi$,
\begin{equation}\label{eq:slack}
 0\le LAw-z(\xi),\qquad |LAw-z(\xi)|_1\le D_y(\xi)-T.
\end{equation}
In particular, writing $D=D_y(\xi)$, injectivity of $A$ gives
$\operatorname{diam} C_\xi\ll_g\min(1,D/L)$.
The polytopes contain the grid cells at small residues. If $\|n(v)y\|<2^{-T-h}$, divide the nearest integer by $n(v)$ and reduce to obtain $\xi$. Then
\begin{equation}\label{eq:grid}
 \prod_i [h_i v_i/L,h_i(v_i+1)/L]\ \cap Q \ \subset C_\xi .
\end{equation}
The denominator divides $n(v)$, and moving across this cell costs at most $h$ in the last inequality of \eqref{eq:cell}.

Let $N_j$ count the nonempty polytopes with $u_j\le D<2u_j$. For every integer $B\ge2$,
\begin{equation}\label{eq:local}
 N_j\ll_g (1+L/(Bu_j))^d M_j(B).
\end{equation}
To see this, put $u=u_j$ and cover $Q$ by $O_d((1+L/(Bu))^d)$ cubes of side at most $Bu/L$. For the polytopes meeting one cube the possible $z$ lie, by \eqref{eq:slack}, in a box of side at most $(d+2)Bu$. Cover the latter by a bounded number of boxes of side $Bu$ and use the change of denominator following Proposition~\ref{prop:count}.

\begin{lemma}\label{lem:dust}
Uniformly for $y$ varying with $L$ and $0<\eta<1/4$ fixed, we have
\begin{align}
 \limsup_{L\to\infty}\#\{\xi:D\ge\eta L\}&\ll_g \eta^{-1},
 \label{eq:big}\\
 \limsup_{L\to\infty}\sum_{R_L\le D\le\eta L}(D/L)^d
 &\ll_g \eta^{d-1} \qquad(R_L\to\infty).
 \label{eq:dust}
\end{align}
Both estimates hold for any $T=T_L>1$. There is also a function $\psi_g(R)\to0$ as $R\to\infty$ for which the right side of \eqref{eq:dust}, with $R_L$ replaced by a sufficiently large fixed $R$, can be taken to be $C_g\eta^{d-1}+\psi_g(R)$.
\end{lemma}

\begin{proof}
Choose a fixed integer $B_*$ large enough for Proposition~\ref{prop:count}. We call $j$ exceptional for $B$ if $M_j(B)>CB$, with $C$ as in Proposition~\ref{prop:count}. Each $B\ge B_*$ has only finitely many exceptional indices. At most one of the fractions can have $D>dL+2$, since their denominators all divide the integer with prime exponents $\lfloor L\sum_i A_{pi}/\log p\rfloor$, of size at most $2^{dL}$. For the remaining terms of \eqref{eq:big} use $B=\max(B_*,\lceil L/u_j\rceil)$ in \eqref{eq:local}. There are only boundedly many possible $B$ for fixed $\eta$ and $u_j\ge\eta L/2$. Thus all relevant indices are eventually nonexceptional. Summing $O_g(1+L/u_j)$ over the dyadic scales up to $dL+2$ proves \eqref{eq:big}.

For the second estimate fix $r_0$ with $2^{r_0}\ge B_*$. Take $R$ large enough that $M_j(2^{r_0})\le C2^{r_0}$ whenever $2u_j\ge R$. Suppose first that $L/u_j\ge 2^{r_0}$, and choose the largest $r\ge r_0$ with $2^r\le L/u_j$ and $M_j(2^r)\le C2^r$. By \eqref{eq:local} the contribution of $j$ is $O_g(2^{-r(d-1)})$. If $2^{r+1}\le L/u_j$ then $j$ is exceptional for $2^{r+1}$. Summing over these indices costs
\begin{equation}\label{eq:sum}
 O_g\left(\sum_{r\ge r_0}(r+1)2^{3(r+1)-r(d-1)}\right).
\end{equation}
This tends to zero as $r_0\to\infty$ because $d\ge5$.

All other contributions are $O_g((u_j/L)^{d-1})$ per index. This follows directly if $2^r\le L/u_j<2^{r+1}$. For $L/u_j<2^{r_0}$ use $B=\max(B_*,\lceil L/u_j\rceil)$ as above. With $r_0$ fixed these choices are bounded and $u_j$ tends to infinity, so they are eventually nonexceptional, with the same implied constant independent of $r_0$. Summing over $u_j\le\eta L$ gives $O_g(\eta^{d-1})$. We may send $r_0$ to infinity after $L$ for $R_L\to\infty$. For fixed $R$ choose $r_0$ tending to infinity sufficiently slowly with $R$, which gives the last assertion.
\end{proof}

\subsection{Uniform nonconcentration at zero}
\begin{proof}[Proof of Theorem~\ref{thm:gap}]
Fix $T$ large and $0<\delta,\eta<1/4$. We count the grid points with
\begin{equation}\label{eq:band}
 2^{-\delta L}<\|n(v)y\|<2^{-T-h}.
\end{equation}
Associate to each such point the fraction from \eqref{eq:grid}. When $D\le\eta L$ the union of the corresponding cells has volume at most a constant times the sum in \eqref{eq:dust} with $R=T$. For each of the other fractions the grid points must satisfy
\[
 D+|z(\xi)|_1-\delta L < L|w(v)|_1
 \le D+|z(\xi)|_1-T .
\]
The left inequality follows from the exact error $|n(v)(y-\xi)|$. In particular $\xi=y$ gives no points here. Fixing all but one coordinate bounds the proportion in such a slab by $O_g(\delta+1/L)$. The grid cells have disjoint interiors, each of volume $\prod h_i/L^d$ except for a boundary proportion $O_g(1/L)$. By Lemma~\ref{lem:dust} the limsup of the proportion in \eqref{eq:band}, uniformly in $y$, is at most
\[
 C_g\big(\eta^{d-1}+\psi_g(T)+\delta/\eta\big).
\]
Integrate over any $\mu\in\mathcal M(g)$. By invariance the integrated proportion is precisely $\mu\{2^{-\delta L}<\|x\|<2^{-T-h}\}$. Let $L$ tend to infinity, then let $\delta$ and $\eta$ tend to zero in that order. The bound is uniform in $\mu$, and $T\to\infty$ proves \eqref{eq:gap}.
\end{proof}

\subsection{Limits of the polytopes}
We next need a geometric consequence of the same count. In this part $y=y_L$ is arbitrary and $T=T_L\to\infty$. Write $V_L$ for the union in \eqref{eq:cell}. Denote Lebesgue measure in $Q$ by $|\cdot|$.

\begin{lemma}\label{lem:limit}
From every sequence $L\to\infty$ one can extract a subsequence such that $1_{V_L}$ converges in $L^1(Q)$ to the indicator of a countable union $V$ of closed polytopes of positive volume with disjoint interiors. These polytopes are limits of the inequalities \eqref{eq:cell}, and the sum of their diameters to the power $d-1$ is finite. For any fixed direction, almost every line in that direction meets only finitely many of the polytopes and meets no two of them at the same point. If $|V|=1$, one of the limiting polytopes equals $Q$.
\end{lemma}

\begin{proof}
Order the polytopes by nonincreasing $s_\xi=\min(d,D/L)$, padding the list with empty entries of size zero. In \eqref{eq:cell} the parameters $z/L$ are bounded and the upper bound on $|w|_1$ can be truncated at $d$. Extract a subsequence along which each entry is either eventually present or eventually absent, and all the sizes and bounded parameters converge. For each entry that is eventually present, its indicator converges pointwise away from finitely many hyperplanes, since the rows of $A$ are nonzero. Discard null limits. The remaining interiors are disjoint since the defining inequalities are strict at interior points. By \eqref{eq:big}, after an initial segment of $O_g(1/\eta)$ entries all the remaining terms have $D<\eta L$ for large $L$. Their total volume has limsup $O_g(\eta^{d-1})$ by \eqref{eq:dust} with $R_L=T_L$. This proves the $L^1$ assertion by first retaining a finite segment and then sending $\eta$ to zero. The number of limiting sizes at least $\eta$ is $O_g(1/\eta)$ by \eqref{eq:big} at $\eta/2$. The diameter bound from \eqref{eq:slack} now gives the asserted summability since $d>2$.

Inside the open cube the possible outward normals are the negatives of the rows of $A$ and the vector $(1,\ldots,1)$. No two are opposite, since a row proportional to $(1,\ldots,1)$ would be strictly positive and force all ratios $\log g_i/\log g_j$ to be rational. Two distinct positive-volume polytopes with disjoint interiors can meet in dimension $d-1$ only along opposite facets. On a face of $Q$ such opposed facets are also impossible since both sets lie in $Q$. Thus their intersection has dimension at most $d-2$.

Project onto the hyperplane perpendicular to the specified line direction. The projections of all pairwise intersections are null and the sum of the projection volumes is finite, proving the assertion about lines. Finally, if a positive-volume polytope is a proper subset of $Q$, it has a relatively open facet patch inside the cube. Almost every line perpendicular to this patch through one of its points meets finitely many mutually disjoint closed intervals, one ending at the patch. An open interval on the outer side is uncovered. This contradicts Fubini's theorem if $|V|=1$.
\end{proof}

\begin{theorem}\label{thm:finite}
For a fixed independent tuple of length $d\ge5$ write
\[
 E_L(g,y)=\frac{1}{|\mathcal B_L|}\sum_{v\in\mathcal B_L}\|n(v)y\|^2.
\]
Along any sequence $L\to\infty$, $E_L(g,y_L)\to0$ if and only if there are rationals $\xi_L$ of reduced denominators $q_L$ supported on $\mathcal P$ with
\begin{equation}\label{eq:approxbox}
 \log q_L=o(L),\qquad |y_L-\xi_L|\le2^{-(d-o(1))L}.
\end{equation}
Any real lifts may be used.
\end{theorem}

\begin{proof}
Suppose the averages tend to zero. Choose $T\to\infty$ with
\[
 T=o(L),\qquad 2^{2T}E_L(g,y_L)\to0.
\] Then \eqref{eq:grid} implies $|V_L|\to1$. On a subsequence as in Lemma~\ref{lem:limit} a limiting polytope equals $Q$. Evaluating its lower inequalities at zero and its upper inequality at $(1,\ldots,1)$ gives $z/L\to0$ and $-\log|y_L-\xi_L|\ge(d-o(1))L$ for the corresponding fractions. Since this works on every subsequence, the claim holds on the original sequence. For instance, minimize $|z|_1/L+d-\min(d,-\log|y_L-\xi|/L)$ over the nonempty list.

Conversely assume \eqref{eq:approxbox}. Fix $\alpha\in(0,1/2)$. If every coordinate of $w(v)$ is in $[\alpha,1-\alpha]$, each prime coordinate of $LAw(v)$ is at least a fixed positive multiple of $L$. Thus $q_L\mid n(v)$ for all large $L$, and $n(v)|y_L-\xi_L|\le2^{-(d\alpha-o(1))L}$. The proportion of excluded vectors is $O_g(\alpha)+o(1)$. Letting $\alpha\downarrow0$ proves the converse.
\end{proof}

\section{Lacunary Kazhdan sets}\label{sec:kaz}
The obstruction in \eqref{eq:approxbox} depends on the prime support of the tuple. We remove it by taking several boxes with a common upper bound on the size of the products. We then use the same random sequence to sample all the boxes, including boxes of different sizes.

\begin{proposition}\label{prop:families}
Let $g^{(1)},\ldots,g^{(t)}$ be multiplicatively independent tuples, each of length $d_i\ge5$, with prime supports $\mathcal P_i$ satisfying $\bigcap_i\mathcal P_i=\varnothing$. Fix $0<\varepsilon<1$. There is a $c>0$ such that for all sufficiently large $L$,
\begin{equation}\label{eq:face}
 \frac1t\sum_{i=1}^t E_{L/d_i}(g^{(i)},y)\ge c
 \qquad\text{whenever }\|y\|\ge2^{-(1-\varepsilon)L}.
\end{equation}
The union $\bigcup_i\Gamma(g^{(i)})$ contains sequences satisfying the conclusions of Theorem~\ref{thm:kaz} for this $\varepsilon$.
\end{proposition}

\begin{proof}
Failure of \eqref{eq:face} gives a sequence along which every average tends to zero. Theorem~\ref{thm:finite} gives $t$ approximations to the same lift with denominators $2^{o(L)}$ and errors at most $2^{-(1-o(1))L}$. Distinct fractions would be separated by at least the reciprocal of the product of their denominators. They therefore coincide. The common denominator is one by the support condition, contradicting the restriction on $y$.

Write $\mathcal B^{(i)}_s$ for the exponent box of the $i$th tuple at scale $s$ and $n_i(v)$ for its product. Denote by $\pi_{i,L}$ the law of $n_i(v)$ for $v$ uniform in $\mathcal B^{(i)}_{L/d_i}$, and by $\pi_L$ the average of these $t$ measures. Then \eqref{eq:face} bounds the expectation of $\|ny\|^2$ under $\pi_L$. Every product in its support satisfies $\log n\le L$. We may take $0<c<1/4$.

\smallskip\noindent\emph{Intervals on the logarithmic scale.}
Fix $0<h<1/4$ and $0<\tau<1$. For nonnegative integers $j$ put
\[
 I_j=[jh,(j+1-\tau)h),\qquad
 F_{ij}=\{n\in\Gamma(g^{(i)}):\log n\in I_j\}.
\]
Each $F_{ij}$ is nonempty for all sufficiently large $j$. To see this, let $h_1,h_2$ be the logarithms of the first two generators of the tuple. The ratio $h_2/h_1$ is irrational. A fixed finite list of nonnegative multiples of $h_2$ modulo $h_1$ meets every open interval of length $(1-\tau)h$ on the circle of circumference $h_1$. For large $j$ one can add a nonnegative multiple of $h_1$ to one of these representatives to reach $I_j$. Fix $j_0$ valid for all tuples.

We need two counting estimates. First, for each $i$,
\begin{equation}\label{eq:window}
 \limsup_{\substack{L\to\infty\\L/h\in\Z}}\ \frac{L}{h}
 \sup_{0\le j<L/h}\frac{|F_{ij}|}{|\mathcal B^{(i)}_{L/d_i}|}
 \le C
\end{equation}
with $C$ independent of $h,\tau$. Here and below $L/h$ is a positive integer. Every product counted in the numerator is represented in the larger box $\mathcal B^{(i)}_L$. In that box fix all exponents except the first two. For each second exponent $v_2$ at most one first exponent is possible since $h<h_1$. The values $v_2 h_2/h_1$ modulo one must lie in a translated interval of length at most $h/h_1$. Equidistribution of the irrational rotation bounds the proportion of such $v_2$ by $h/h_1+o(1)$ uniformly in the translate. Uniformity follows by outer approximation on a fixed fine grid followed by refinement of the grid. Division by $\lfloor L/h_1\rfloor+1$ gives an upper bound $(h+o(1))/L$ for the proportion in the larger box. Now $|\mathcal B^{(i)}_L|/|\mathcal B^{(i)}_{L/d_i}|\to d_i^{d_i}$, which proves \eqref{eq:window}.

Second, for $L=Nh$,
\begin{equation}\label{eq:gaps}
 \pi_L\{n:\log n\notin\bigcup_{j=j_0}^{N-1}I_j\}=\tau+o(1).
\end{equation}
Since $h_2/h_1$ is irrational, at least one of $h_1/h$ and $h_2/h$ is irrational. Varying its exponent in the smaller box while fixing all the others gives equidistribution of $\log n/h$ modulo one, again uniformly in translation. The finitely many products with $\log n<j_0 h$ and the possible endpoint $\log n=L$ have total mass $o(1)$ by multiplicative independence. This proves \eqref{eq:gaps}. The two error terms here and in \eqref{eq:window} need only tend to zero for each fixed $h$.

\smallskip\noindent\emph{One choice in each interval.}
For each $j\ge j_0$ choose a tuple index uniformly and then an integer $m_j$ uniformly from the corresponding $F_{ij}$. Make the choices independent for different $j$. Fix $\tau=c$. For all sufficiently large $N$, the contribution in \eqref{eq:face} from the omitted products is at most $c/2$ by \eqref{eq:gaps}, since $\|ny\|^2\le1/4$. For each $i,j$ with $j_0\le j<N$, multiplicative independence and \eqref{eq:window} give
\[
 \sum_{n\in F_{ij}}\pi_{i,L}\{n\}\|ny\|^2
 \le\frac{|F_{ij}|}{|\mathcal B^{(i)}_{L/d_i}|}
      \frac1{|F_{ij}|}\sum_{n\in F_{ij}}\|ny\|^2
 \le \frac{2C}{N}\frac1{|F_{ij}|}\sum_{n\in F_{ij}}\|ny\|^2.
\]
We may increase $C$ to have $C\ge1$. Summing and averaging over $i$ shows that for $\|y\|\ge2^{-(1-\varepsilon)Nh}$,
\[
 \mathbb E A_N(y)\ge a,\qquad
 A_N(y)=\frac1N\sum_{j=j_0}^{N-1}\|m_j y\|^2,\qquad
 a=\frac{c}{4C}>0 .
\]
In particular $a$ is independent of $h$.

For fixed $y$ in the indicated arc, Hoeffding's inequality \cite{Hoeffding} gives
$\Pr\{A_N(y)<a/2\}\le\exp(-c_1 N)$ with $c_1>0$ independent of $h$. The function $A_N$ has Lipschitz constant at most $2^{Nh}$, since $m_j<2^{Nh}$ for $j<N$ and $t\mapsto\|t\|^2$ is $1$-Lipschitz. Choose a net in the arc of mesh $a2^{-Nh}/4$ and cardinality $O_a(2^{Nh})$. The probability that $A_N$ is below $a/4$ anywhere on the arc is at most
\[
 C_a\exp((h\ln 2-c_1)N).
\]
Take $h_0<\min(1/4,c_1/\ln 2)$. For each $0<h<h_0$ these probabilities are summable. By the first Borel--Cantelli lemma a single realization satisfies the lower bound simultaneously for all sufficiently large $N$.

Set $\lambda=2^h$, $\lambda_0=2^{h_0}$ and $n_k=m_{j_0+k-1}$ for $k\ge1$. The first $N$ entries include all those used in $A_N$. The bound $|e^{2\pi it}-1|^2\ge16\|t\|^2$ proves \eqref{eq:prefix} with $\rho=4a$. The asserted location of each term follows from the choice of $I_j$.
\end{proof}

\begin{proof}[Proof of Theorem~\ref{thm:kaz}]
Use the six tuples obtained from the six primes by deleting one entry. Their supports have empty intersection, so Proposition~\ref{prop:families} applies. For fixed $x\ne0$ the lower bound in \eqref{eq:prefix} holds for all sufficiently large $N$. Integration against the spectral measure as in Corollary~\ref{cor:norigid} gives \eqref{eq:meanunitary}. Removing a finite initial segment does not change the lower limit.
\end{proof}

Six pairwise coprime integers greater than one also suffice. If a prime $p$ belongs to every support, all the box averages at $1/p$ tend to zero. Thus the support condition is necessary for \eqref{eq:face}. The Kazhdan property of the full semigroup on five primes does not follow from this argument.

\begin{remark}\label{rem:endpoint}
The exponent in \eqref{eq:prefix} cannot be replaced by $1$ for sequences with the stated location of their terms. The location bound gives $n_k\le C_\lambda\lambda^k$ for a constant depending also on the initial index. Taking $x_N=\lambda^{-N}$ gives, for large $N$,
\[
 \frac1N\sum_{k=1}^N |e^{2\pi i n_k x_N}-1|^2
 \le\frac{4\pi^2 C_\lambda^2}{N}\sum_{k=1}^N\lambda^{2(k-N)}
 =O_\lambda(1/N).
\]
\end{remark}

\section{Occurrence of finite words}\label{sec:digits}
The proof has two parts. First, if a positive proportion of products contain only $o(H)$ occurrences of a word, we obtain a limiting probability measure carried by the rational points. Second, a slowly increasing integer multiplier sends almost all this mass close to zero. Lemma~\ref{lem:limit} then forces entire line segments to lie in single polytopes, contrary to the arithmetic of their endpoints.

\subsection{A density theorem on the circle}
We use the circle case of Hochman's dense-orbit theorem \cite{Hochman}. We give a proof to make explicit the precise conclusion we need. For integers $A,B>1$ let
\[
 K(x)=\overline{\{B^j x:j\ge0\}}\subset\T .
\]
The closure is taken in the circle. Notice that $K(Ax)=A K(x)$, since multiplication is continuous and the circle is compact.

\begin{lemma}[Hochman]\label{lem:hochman}
Let $A,B$ be multiplicatively independent and let $\mu$ be a $T_A$-invariant probability measure. For $\mu$-almost every irrational $x$ we have $K(x)=\T$.
\end{lemma}
\begin{proof}
We use a consequence of irrational rotation. If a closed set $F$ contains
\[
                 z+c B_0^j\pmod 1 \qquad(j\in\Z)
\]
for some real $c\ne0$ and some positive power $B_0$ of $B$, then for any positive power $A_0$ of $A$ and each $\delta>0$, the sets $A_0^n F$ are $\delta$-dense for a set of $n$ of natural density one. Here $\delta$-dense means that every point is at distance strictly less than $\delta$ from the set. To see this, write
\[
 |c|A_0^n=B_0^{k_n+t_n},\qquad k_n\in\Z,\quad 0\le t_n<1.
\]
Then $A_0^n F$ contains a translate, possibly reflected, of the forward $B_0$-orbit of $B_0^{t_n}$, by starting at $j=-k_n$. The set of $t\in[0,1]$ for which this forward orbit is $\delta$-dense is relatively open and has full Lebesgue measure. Openness follows from a finite subcover. Full measure follows from ergodicity of multiplication by $B_0$ for Lebesgue measure and the change of variable $t\mapsto B_0^t$. Equidistribution of $t_n$ follows from irrationality of $\log_{B_0}A_0$. Approximation of the open set from inside by finite unions of intervals proves the assertion.

There are two elementary sources of these two-sided configurations. If $F$ is infinite, compact and $B_0 F\subset F$, choose nonzero real differences $d_i$ of points of $F$ modulo one with $d_i\to0$. Choose integers $l_i\to\infty$ with $1\le B_0^{l_i}|d_i|<B_0$ and pass to a subsequence with $B_0^{l_i}d_i\to c\ne0$. For each fixed $j\in\Z$ we have $l_i+j\ge0$ eventually. Hence $cB_0^j\bmod 1\in F-F$ by closedness. Also, if a rational $r$ is an accumulation point of a compact $B$-invariant set $K$, take $d_i$ to be the differences of points of $K$ from $r$. Take $B_0$ to be a power of $B$ such that $B_0^l r$ is constant for all large $l$, which is possible by eventual periodicity. The same argument gives $z+cB_0^j\bmod 1\in K$ for every $j\in\Z$, with $z$ this constant.

If the irrational points have zero mass there is nothing to prove. Otherwise we restrict and normalize $\mu$ on these points, since both rationality and irrationality are preserved in both directions by $T_A$. For irrational $x$ every rational point of $K(x)$ is an accumulation point, since the orbit itself contains no rational point. The event that $K(x)$ meets $\Q/\Z$ is invariant under $T_A$ in both directions. On this event $K(A^n x)$ is $\delta$-dense for a set of $n$ of density one by the preceding argument. Integrating the Ces\`aro averages of the indicator of failure of $\delta$-density on this invariant event gives zero in the limit by bounded convergence. Each integral is the same by invariance. Letting $\delta$ decrease to zero through a sequence proves $K(x)=\T$ almost surely on this event.

Suppose that the complementary event has positive measure and restrict and normalize on it. Choose any integer $q\ge2$ coprime to $AB$, and put $r=1/q\bmod 1$. Take powers $A_0,B_0$ of $A,B$ respectively which fix $r$ modulo one. For $s\ge1$ put
\[
 K_s(x)=\bigcap_{i=0}^{s-1}(K(x)-ir).
\]
We have $B_0 K_s(x)\subset K_s(x)$ and $A_0^n K_s(x)\subset K_s(A_0^n x)$. These are measurable compact sets, possibly empty. The map $x\mapsto K(x)$ is Borel in the Hausdorff metric since hitting an open set is tested on the countable orbit. For a fixed compact set $D$, the condition that such a finite intersection meets $D$ is closed as a condition on $K$ by compactness. This also gives measurability of the corresponding tests on difference sets, by using pairs of points.

We prove by induction that $K_s(x)$ is nonempty almost surely. This holds for $s=1$. A nonempty $K_s(x)$ is infinite since it contains no rational point and is forward invariant under $B_0$. Apply the difference construction to $F=K_s(x)$. Then $K_s(A_0^n x)-K_s(A_0^n x)$ is $\delta$-dense for a set of $n$ of density one. The integration argument, now using invariance under $T_{A_0}$, gives $K_s(x)-K_s(x)=\T$ almost surely. In particular two members differ by $r$, giving a member of $K_{s+1}(x)$. Taking $s=q$ gives a translate of the entire $q$-point grid in $K(x)$. Taking countably many such $q$ tending to infinity forces $K(x)=\T$ almost surely, contradicting the absence of rational points.
\end{proof}

\subsection{A positive proportion of exponent vectors}
\begin{proof}[Proof of Theorem~\ref{thm:digits}]
It suffices to prove the conclusion for a single prescribed word $w$. A finite list is then handled by the union bound. We may replace $w$ by the word $W=1w1$, since every occurrence of $W$ gives a distinct occurrence of $w$. In particular, leading zeros introduced in the proof cannot create an occurrence of $W$. Removing all factors $b$ from $a$ cannot increase the count, as appending zeros preserves all existing occurrences. Thus suppose $b\nmid a$.

Use the tuple $(b,g_1,\ldots,g_l)$ and write $h_0=\log b$, $h_i=\log g_i$ for $i\ge1$, and $h=\sum_{i=0}^l h_i$. Choose a fixed integer $C$ with
\[
 C h_0>\max_{1\le i\le l}h_i,\qquad
 C>2+\sum_{i=1}^l\operatorname{ord}_p(g_i)\quad(p\mid b).
\]
Put $K=CH$, $L=K h_0$, $\mathcal V_H=\{0,\ldots,H-1\}^l$ and $N_v=a\prod_i g_i^{v_i}$. Suppose that along a sequence $H\to\infty$ with $a=a_H$ there are subsets $E_H\subset \mathcal V_H$ of cardinality at least $\gamma H^l$, for some fixed $\gamma>0$, such that each $N_v$ for $v\in E_H$ contains at most $\eta_H H$ occurrences of $W$. Define two probability measures on the circle,
\[
 \mu_H=\frac1{K H^l}\sum_{v\in \mathcal V_H}\sum_{j=1}^K\delta_{N_v/b^j},
 \qquad
 \nu_H=\frac1{K|E_H|}\sum_{v\in E_H}\sum_{j=1}^K\delta_{N_v/b^j}.
\]
Take a subsequence with weak limits $\mu,\nu$. Shifting $j$ changes each average against a bounded test function by $O(1/K)$ times its supremum norm. Thus both limits are $T_b$-invariant. Shifting $v_i$ in the full box gives $T_{g_i}$-invariance of $\mu$. Since $|E_H|\ge\gamma H^l$, we have $\nu_H\le\gamma^{-1}\mu_H$ and hence $\nu\le\gamma^{-1}\mu$.

Let $m$ be the length of $W$ and $[W]_b$ its integer value in base $b$. The open interval
\[
 I=\big([W]_b b^{-m},([W]_b+1)b^{-m}\big)
\]
is contained in the digit cylinder for $W$. For $m\le j\le K$, membership of $N_v/b^j\bmod1$ in $I$ gives an occurrence of $W$ starting at digit $j-1$ and proceeding towards the units digit. Since the first digit of $W$ is nonzero, membership is impossible if $j$ exceeds the length of the ordinary expansion. Thus $\nu_H(I)\le(\eta_H H+m)/K\to0$ and $\nu(I)=0$ by weak convergence. Invariance implies that $\nu$-almost every forward $T_b$-orbit misses $I$. Lemma~\ref{lem:hochman} applied to $\mu$ with $A=g_1,B=b$ and the domination of $\nu$ now give
\[
                            \nu(\Q/\Z)=1 .
\]

\smallskip\noindent\emph{From rational mass to small residues.}
Put $q_s=s!$. Each rational point is sent to zero by $q_s$ for all sufficiently large $s$. Bounded convergence gives
\[
                     \int\|q_s x\|^2\,d\nu(x)\longrightarrow0 .
\]
For each fixed $s$ the integrand is continuous. We can therefore choose $s=s(H)\to\infty$ so slowly that, with $Q_H=s(H)!$,
\[
 \log Q_H=o(H),\qquad e_H=\int\|Q_H x\|^2\,d\nu_H(x)\to0 .
\]
At stage $s$ require $\log(s!)/H<1/s$ and the integrals for $\nu_H$ and $\nu$ at $s!$ to differ by at most $1/s$ before passing to that stage. Choose $T=T_H\to\infty$ sufficiently slowly that $2^{2T}e_H\to0$. By Markov's inequality all but $o(K|E_H|)$ of the pairs $v\in E_H$, $1\le j\le K$ satisfy
\[
                 \|Q_H N_v/b^j\|<2^{-T-h}.
\]

\smallskip\noindent\emph{The columns in the exponent box.}
Take $y=Q_Ha/b^K$ in \eqref{eq:cell}. The residue just displayed is the residue at exponent vector $(K-j,v)$. For $v\in \mathcal V_H$ its transverse cell is
$\prod_{i=1}^l[h_i v_i/L,h_i(v_i+1)/L]$. These cells partition, up to boundaries, the fixed rectangle
\[
 Q'=\prod_{i=1}^l[0,h_i/(C h_0)]\subset[0,1]^l .
\]
Write $B_H$ for the union of the transverse cells indexed by $E_H$, so $|B_H|\ge\gamma|Q'|$. Each column has $K$ levels of equal height $1/K$. By \eqref{eq:grid} the union $V_L$ of the polytopes satisfies
\[
 \big|([0,1]\times B_H)\setminus V_L\big|\longrightarrow0 .
\]
Pass to an $L^1$ limit $1_V$ as in Lemma~\ref{lem:limit}. The same statement holds with $V$ in place of $V_L$. It follows that for a set of $w'\in Q'$ of positive measure almost all of $[0,1]\times\{w'\}$ belongs to $V$. To see this, let $f(w')$ be the uncovered length of this segment. For any $\varepsilon>0$ we have
\[
 |\{w'\in Q':f(w')\le\varepsilon\}|
 \ge |B_H|-\varepsilon^{-1}\int_{B_H} f .
\]
Let $H\to\infty$ and then $\varepsilon\downarrow0$. By the assertion about lines in Lemma~\ref{lem:limit}, almost every such segment is covered by a finite union of pairwise disjoint closed intervals. It must then be contained in one limiting polytope.

We show that the last event has measure zero. For each entry in the limiting list we may pass to a further diagonal subsequence so that the fractions in it are either always equal to $y$ or always different from $y$. In the first case, after another subsequence choose a fixed $p\mid b$ with $\operatorname{ord}_p(a)<\operatorname{ord}_p(b)$. At the bottom of a column over $Q'$ the available prime exponent is at most $H\sum_{i=1}^l\operatorname{ord}_p(g_i)$. The denominator of $y$ has exponent at least $(K-1)\operatorname{ord}_p(b)-\operatorname{ord}_p(Q_H)$ there, and $\operatorname{ord}_p(Q_H)=o(H)$. By the choice of $C$ the difference divided by $L$ stays bounded away from zero, so the limiting polytope misses the bottom of every such column.

In the second case rational separation gives $|y-\xi|\ge1/(b^K q)$, where $q$ is the denominator of $\xi$. Hence $D_y(\xi)\le L$. Write $z^*=\lim z(\xi)/L$. For a full vertical segment the two endpoint inequalities in \eqref{eq:cell} imply
\[
 z^*\le A(0,w'),\qquad 1+|w'|_1\le1+|z^*|_1.
\]
Since the columns of $A$ sum to one, we must have $z^*=A(0,w')$. Injectivity gives at most one such $w'$ per limiting polytope. The list is countable, a contradiction.
\end{proof}

\subsection{Finite-state prediction}
A deterministic predictor with at most $M$ states consists of a finite state set of size at most $M$, an initial state, a predicted digit for each state and a transition rule depending on the state and the actual digit. Thus the prediction precedes observation of the digit. The digits are read from the units digit upwards. Let $P_M(n)$ be the smallest possible number of wrong predictions in reading the ordinary expansion of $n$.

\begin{corollary}\label{cor:prediction}
For each fixed $M\ge1$ the conclusion of Theorem~\ref{thm:digits} holds with the minimum word count replaced by $P_M$. The predictor, including its initial state, may be chosen separately for each integer. The same holds for the number $D_b(n)$ of changes between adjacent digits and for
\[
 E_s(n)=\min_P\#\{s\le j<J:c_j\ne P(c_{j-1},\ldots,c_{j-s})\},
\]
where $s\ge1$ is fixed, $c_0,\ldots,c_{J-1}$ are the digits of $n$ from the units digit upwards, and $P$ ranges over all maps from $s$ digits to one digit.
\end{corollary}
\begin{proof}
Take $k$ with $b^k>M$. From each state only one string of $k$ consecutive digits can be read without error, since each correct digit determines the next state. Choose a string which cannot be read without error from any state. Each occurrence of its reversal in the usual expansion forces an error, and one error belongs to at most $k$ such occurrences. Hence
\[
 k P_M(n)\ge\min_{|w|=k} C_w(n).
\]
This holds even though the chosen string may depend on the predictor. A predictor using the previous $s$ digits can start with a padded state, update the last $s$ digits at every step and make at most $s$ additional errors at the beginning. Thus $P_{b^s}(n)\le E_s(n)+s$. Finally $E_1(n)\le D_b(n)$ by predicting the preceding digit.
\end{proof}

\subsection{Orbit segments in arbitrary bases}
The same domination argument gives a uniform assertion for invariant measures. Here the choice of the base is unrestricted.

\begin{corollary}\label{cor:visits}
Assume the hypotheses of Theorem~\ref{thm:gap}. Fix any integer $b\ge2$, a nonempty open interval $I\subset\T$ and positive numbers $\eta_N\to0$. Then
\[
 \sup_{\substack{\mu\in\mathcal M(g)\ {\rm nonatomic}\\ a\in\Z\setminus\{0\}}}
 \mu\left\{x:\frac1N\sum_{j=0}^{N-1}1_I(ab^jx)\le\eta_N\right\}
 \longrightarrow0 .
\]
\end{corollary}
\begin{proof}
Suppose along a subsequence the indicated events have mass at least $\gamma>0$ for choices $\mu_N,a_N$. Average the laws of $a_N b^j x$ over $0\le j<N$, first with $x$ of law $\mu_N$ and then with $x$ of law $\mu_N$ conditioned on the indicated event. Pass to weak limits $\mu,\nu$ respectively. Both are $T_b$-invariant by the endpoint estimate, $\nu\le\gamma^{-1}\mu$ and $\nu(I)=0$. Every unconditioned image is a nonatomic measure in $\mathcal M(g)$, since the multiplications commute and are finite-to-one. Corollary~\ref{cor:limits} gives that $\mu$ is nonatomic. At least one $g_i$ is multiplicatively independent of $b$, since otherwise all the $g_i$ would be pairwise dependent. Lemma~\ref{lem:hochman} for this $g_i$ and $b$ gives dense $T_b$-orbits $\mu$-almost everywhere. This contradicts $\nu(I)=0$ and $T_b$-invariance of $\nu$.
\end{proof}

\section{A restriction on invariant measures}\label{sec:distal}
Return to the tuple $g=(g_1,\ldots,g_d)$ of Theorem~\ref{thm:gap}. We use \eqref{eq:gap} first for returns of single maps and then for invariant self-joinings of the entire action. For every nonatomic $\mu\in\mathcal M(g)$ it gives
\begin{equation}\label{eq:allfreq}
 \sup_{a\in\Z\setminus\{0\}}\mu\{x:\|ax\|<r\}\le\omega_g(r).
\end{equation}
The image under multiplication by $a$ is invariant and nonatomic.

This excludes partial rigidity for every $T_b$ with $b>1$ in the semigroup. Otherwise for some $\eta>0$ and $n_j\to\infty$ we would have $\liminf_j\mu(A\cap T_b^{-n_j}A)\ge\eta\mu(A)$ for every measurable $A$. Sum over a finite partition into arcs of length $<r$ to see that the liminf of the mass in \eqref{eq:allfreq} with $a=b^{n_j}-1$ is at least $\eta$, a contradiction.

\subsection{The natural extension and its factors}
The action on the circle need not be invertible. In the natural extension a point specifies a compatible choice of all predecessors. This allows us to use factors of a group action, in the setting of \cite{Zimmer,Glasner}. Assume that $\mu\in\mathcal M(g)$ is ergodic for the semigroup action and consider its natural extension to a $\Z^d$-action. For two systems $X$ and $Y$ with actions of the same group, a factor map is a measure-preserving map $\pi:X\to Y$ satisfying $\pi(\gamma x)=\gamma\pi(x)$ for every group element $\gamma$ and almost every $x$. We call $Y$ a factor of $X$ and identify it with the sub-$\sigma$-algebra of inverse images under $\pi$. An inverse limit of increasing factors is the system associated with the $\sigma$-algebra they generate. We call the extension distal if it is obtained from the one-point system by a countable ordinal tower of isometric extensions and inverse limits. At an isometric step we use a measurable model over the base with a compact metric fiber, on which the action maps between fibers by isometries. Distality over a factor $Y$ has the same definition with the tower starting at $Y$. All probability spaces are standard, and equalities of factors are understood modulo null sets.

\begin{theorem}\label{thm:distal}
Let $d\ge5$ and let $g_1,\ldots,g_d$ be multiplicatively independent. Let $\mu\in\mathcal M(g)$ be ergodic for the semigroup action. If its natural extension is distal over a factor $Y$, then its conditional measures over $Y$ are uniform on a fixed finite number of points. In particular, if the natural extension is distal, then $\mu$ is supported on a finite orbit.
\end{theorem}

\begin{proof}
For an ergodic group action on $(X,\mu_X)$ consider the property that
\[
 \lambda\longmapsto \lambda\{(x,x'):x=x'\}
\]
is continuous on invariant self-joinings, in the topology of convergence on measurable rectangles. A self-joining is a probability measure on $X\times X$ invariant when the same group element acts in both coordinates and having both marginals equal to $\mu_X$. In this topology integrals of $f(x)g(x')$ converge for bounded measurable functions by simple approximation.

The natural extension has this property. Realize it by coordinates $x_v\in\T$ for $v\in\Z^d$, with $x_{v+e_i}=g_i x_v$ for the standard basis vectors $e_i$, and take the invariant law with coordinate law $\mu$. The action shifts the indices. For any finite list of indices choose $w$ below all of them coordinatewise. Sampling $x_w$ with law $\mu$ determines the entire list by multiplication. Invariance makes these finite distributions consistent when one chooses an earlier $w$, giving the required invariant measure. Equality in coordinate zero coincides almost surely under each joining with equality in every coordinate. Equality at any predecessor implies equality at zero and has the same probability by invariance. Use the countable cofinal predecessors $(-n,\ldots,-n)$. The law of $x_0-x'_0$ is invariant. Its mass at zero is approximated uniformly, to error at most $\omega_g(r)$, by integrating a continuous function between zero and one supported on $\{\|t\|<r\}$ and equal to one at zero. The latter functional is continuous, by approximation on $\T^2$ by finite sums of products. This proves the property. 

Ergodicity of the semigroup action on the circle implies ergodicity of the natural extension. For an invariant event its conditional probability given coordinate zero defines a submeasure of $\mu$ invariant under each multiplier and hence proportional to $\mu$. Its bounded density is fixed by each adjoint Koopman operator, and therefore by the corresponding isometry, by equality in Cauchy--Schwarz. The conditional probabilities given the cofinal predecessors are therefore constant, and martingale convergence finishes the assertion.

We give three observations for any ergodic group action with this continuity property. The first concerns inverse limits. The other two allow us to remove one isometric step at a time from a distal presentation. For a factor $\pi:X\to Y$ write $\mu_X=\int\mu_y\,d\mu_Y(y)$ for disintegration into probability measures on the fibers $\pi^{-1}(y)$. Uniqueness of disintegration implies equivariance of the conditional measures. The mass $\mu_y\{x\}$ at a sample $x$ over $y$ is invariant, hence constant almost surely. Thus either the conditionals are nonatomic or they are uniform on a fixed finite number $q$ of points.

\smallskip\noindent First, an increasing sequence of proper factors cannot generate $X$. The relatively independent self-joining over each factor, obtained by taking independent samples from the same conditional measure, has diagonal mass zero or $1/q\le1/2$ for a proper factor. For a sequence of factors with $\sigma$-algebras $\mathcal A_j$, the value of the corresponding joining on $B\times C$ is
\[
 \int\mathbb E(1_B\mid\mathcal A_j)\mathbb E(1_C\mid\mathcal A_j)\,d\mu_X .
\]
If they increase to the full $\sigma$-algebra this tends to $\mu_X(B\cap C)$ by $L^2$ martingale convergence. The limit is the diagonal joining, contradicting continuity of its mass.

\smallskip\noindent Second, an isometric extension $X\to Y$ has finite fibers up to null sets. Otherwise restrict the relatively independent joining over $Y$ to pairs at fiber distance $<1/n$ and normalize. Each event has positive probability by compactness and is invariant. The marginals are unchanged by ergodicity, and the new joinings have zero diagonal mass. They converge to the diagonal on rectangles. For functions of the form $a(y)f(z)$ with $a$ bounded measurable on the base and $f$ continuous on the fiber, the values at the two samples differ uniformly by $o(1)$. Finite sums are dense in $L^2$ and the marginals are fixed. This contradicts continuity.

\smallskip\noindent Third, the property descends under any extension with uniform $q$-point conditional measures. Lift a joining of $Y$ by independent conditional sampling over its two coordinates. This operation is continuous on rectangles, since it integrates products of conditional expectations. The lifted diagonal mass equals the original diagonal mass divided by $q$.

Use transfinite induction on the height of a distal presentation over $Y$ for systems with the continuity property. The zero step is the identity over $Y$. At a successor step the last two observations give a finite extension of a system having the same property. By induction the intermediate system is finite over $Y$. Composition preserves finiteness, since the conditional measures of the composite are finite mixtures of the conditional measures of the last step. At a countable limit step the first observation applied to a cofinal sequence implies that a previous stage already gives the full system. This proves the relative assertion. For $Y$ a point, the system is finite. Its circle factor is a finite ergodic system, hence a single finite orbit.
\end{proof}

\section{A lemma on separated scales}\label{sec:scales}
We turn to Proposition~\ref{prop:count}. In the rest of the paper $\mathcal P$ is any fixed nonempty finite set of primes, $k=|\mathcal P|$, $S=\mathcal P\cup\{\infty\}$ and $s_0=k+1$. The dimension of an exponent box no longer enters. We explain how the arithmetic argument is organized. A list of fractions near $y$ gives a vector of their differences. At the real place these differences are small. At a prime the denominators give upper bounds which may be large. A product of the local bounds for one nonzero difference can never be less than one. We therefore use a different basis of differences at each place. What matters is the sum of the logarithmic bounds over all elements of these bases and all places. Section~\ref{sec:reduce} shows how a long list forces this sum to be negative on a suitable space of forms. We first prove that such spaces, with a nonzero vector satisfying the local bounds, cannot occur at too many separated scales.

\subsection{Filtrations and costs}
For a rational vector space $V$ of linear forms in $n$ variables, take at each $v\in S$ a rational basis $L_{av}$ with real costs $c_{av}$. Use the increasing filtration given by spans of basis elements of cost at most $t$. The cost of a nonzero element is the least $t$ at which it enters. Use intersection filtrations on subspaces and image filtrations on quotients. A basis is adapted to a filtration if each filtration space is spanned by a subset of the basis. Total cost at a place is the sum for an adapted basis, equivalently the minimum cost sum of a basis. It is additive for a subspace and its quotient. The mean cost is the sum of total costs over $S$ divided by dimension. For example, if $X,Y$ are a basis of costs $0,1$ at a place, the cost of $X+Y$ is $1$. In the quotient by the line spanned by $X+Y$, the class of $Y$ has cost $0$ because it is also represented by $-X$. This illustrates why the image filtration is used on quotients.

Call $V$ semistable if each nonzero rational subspace has mean cost at least that of $V$.

We use the following consequence of Andr\'e's tensor theorem for multifiltered vector spaces \cite[Theorem 0.5 in print, Theorem 0.7 on arXiv]{Andre}. If $V$ is semistable of mean cost $\gamma$, every nonzero quotient of $\Sym^d V$ with its induced filtrations has mean cost at most $d\gamma$. To apply the theorem, use the negatives of the costs as weights for the decreasing filtrations. The tensor power has mean cost $d\gamma$ and is semistable. A quotient of $\Sym^d V$ with induced filtrations is a quotient of the tensor power with those same image filtrations. The kernel has total cost at least its dimension times $d\gamma$, so subtraction gives the asserted upper bound for the quotient. The filtration in the symmetric power is the span of monomials of cost at most the threshold, with costs added with multiplicity.

A bit bound $b$ means that absolute numerators and positive denominators are at most $2^b$. Fix $C_0\ge1$, $\delta>0$, and $C_b>0$. Define the bit bound $\mathfrak b=2^{C_b B^3\log B}$. Normalize $|p|_p=p^{-1}$ and use the ordinary absolute value at infinity.

\begin{lemma}\label{lem:scales}
There are constants $C_m,C_u,C_r>0$, depending only on the fixed data, with the following property. Put $m=\lceil C_m B^2\rceil$. For all sufficiently large integers $B$ there cannot be $m$ increasing positive integer scales $u_i$ with
\begin{equation}\label{eq:scales}
 \log u_1\ge C_u B^3\log B,\qquad \log(u_{i+1}/u_i)\ge C_r B\log B,
\end{equation}
each carrying the following data.
\begin{enumerate}
\item A semistable space of all linear forms in $2\le n_i\le C_0B$ variables, of mean cost at most $-\delta$. Its specified bases $L_{iav}$ have bit bound $\mathfrak b$ and their costs satisfy $|c_{iav}|\le C_0B$.
\item A nonzero rational vector $x_i$ integral outside $S$ with
\begin{equation}\label{eq:small}
 |L_{iav}(x_i)|_v\le 2^{u_i c_{iav}}\qquad(1\le a\le n_i,\ v\in S).
\end{equation}
\end{enumerate}
\end{lemma}

The dimensions, bases and costs may all vary with $i$. We first fix $C_m$ sufficiently large for the estimate in Lemma~\ref{lem:jets}, then choose $C_r$ for \eqref{eq:ratio} and $C_u$ for \eqref{eq:potential}. The proof occupies the next three sections. We use a polynomial with prescribed bounds on its derivatives at the tuple $([x_i])$. To make the product theorem applicable we must also control its order of vanishing on a larger algebraic set. We arrange a gap between these two orders by comparing the dimensions of spaces of derivatives.

\section{The product theorem and successive intersections}\label{sec:prod}
An auxiliary polynomial will vanish to high order at the prescribed tuple of points. We need a product of varieties through the tuple on which this vanishing persists. The first lemma controls the separation of degrees required to find a product. The second controls the height lost in replacing one product by a smaller one.

\subsection{Heights}
Use absolute logarithmic projective heights with Euclidean norm at infinity and maximum norm at finite places. More explicitly, for a projective point represented over a number field $K$, take the sum of the logarithms of the local norms weighted by $[K_v:\Q_v]/[K:\Q]$, over all places of $K$ with absolute values extending those of $\Q$. The product formula makes this independent of the representative. For a primitive integral vector the height is the logarithm of its Euclidean norm. For a projective variety $W$ we write $\hs(W)$ for its nonnegative Faltings height in the standard embedding as in \cite[Section 1]{Evertse}. See also \cite{BGS} for projective heights and intersection theory. We record the precise strength of the height estimates we need.

For a polynomial $\hs(F)$ denotes the projective height of its coefficient vector. For an irreducible $W\subseteq\PP^a$ over $\Qa$ the points of height at most $1+\hs(W)/\deg W$ are Zariski dense in $W$, by Zhang's inequality \cite{Zhang}, in the normalization of \cite[Theorem 8]{Viada}. We also use $\hs(\PP^a)=O((a+1)^2)$, which follows from \cite[Lemma 7(ii)]{Evertse}.

\subsection{Separating the projective factors}
Consider a polynomial $F\ne0$ in $m$ blocks of $n_i$ variables. It is multihomogeneous of multidegree $(d_1,\ldots,d_m)$ if it is homogeneous of degree $d_i$ in each block $i$ separately. Assume $d_i>0$ for all $i$. Let its index at a point be the least $\sum_i|\alpha_i|/d_i$ for a mixed derivative nonzero there. Derivatives are in the ambient homogeneous coordinates. Write $Z_\sigma$ for the closed locus where the index is strictly greater than $\sigma$. Thus we impose vanishing through normalized order $\sigma$, including equality. We use divided derivatives, i.e.\ coefficients of the Taylor expansion. Set $a_i=n_i-1$, $N=\max n_i$ and $M=\sum a_i$. In this section $m\ge2$ and $a_i\ge1$. Varieties and irreducible components are taken over $\Qa$. We write $\PP^a$ for projective $a$-space and $[x]$ for the line represented by a nonzero vector $x$. Thus the ambient variety is $\prod_i\PP^{a_i}$. For example, a term of Taylor degree two in the first block and one in the second contributes normalized order $2/d_1+1/d_2$. The vector $d=(d_i)$ now denotes the multidegree.

In the separation estimate of \cite[Section 4]{Evertse}, the exponent of $mM/\epsilon$ is $M$. We use the defects at all consecutive projections in an interval to replace this exponent by $2N$, with a factor two in the base. We will need its geometric conclusion on the ambient product and a height estimate on a possibly singular subproduct.

\begin{lemma}\label{lem:split}
Let $\sigma\ge0$, $0<\epsilon\le1$, and suppose that
\begin{equation}\label{eq:ratio}
 d_i/d_{i+1}\ge (2mM/\epsilon)^{2N}\qquad(1\le i<m).
\end{equation}
Every irreducible component of $Z_\sigma$ contained in $Z_{\sigma+\epsilon}$ is a product of subvarieties of the individual projective spaces over $\Qa$.
\end{lemma}

\begin{proof}
Split the component into a product across a cut between consecutive factors whenever it equals the product of the projections on the two sides. Repeat inside each resulting consecutive interval until no internal cut is possible. Let $W$ be one of the resulting factors on an interval of length $l\ge2$, relabeled from $1$ to $l$. We show that this is impossible.

Fix a general point of the product of the remaining factors of the component. Then $W$ is an irreducible component of the system of equations on the interval obtained by this specialization. The other components of $Z_\sigma$ meet our original component in a proper closed subset, which on a general such slice does not contain all of $W$. The equations are the derivatives defining $Z_\sigma$, each multiplied by all monomials necessary to restore multidegree $(d_i)$. These extra multiplications do not change the common zero set. Every derivative of these equations of normalized order at most $\epsilon$ in the interval vanishes on $W$, by the product rule.

Write $w=\dim W$ and $s=\sum_{i=1}^l a_i-w>0$. Put $p_i=\dim\pi_{[1,i]}W$, $r_i=\dim\pi_{[i,l]}W$ with $p_0=r_{l+1}=0$, and
\[
 e_i=p_i-p_{i-1},\qquad \delta_i=r_i-r_{i+1}.
\]
The multidegree $D_e$ cut by $e_i$ general hyperplanes in each factor is positive. To prove positivity, work in affine charts and select a transcendence basis greedily from the coordinate functions from left to right. Exactly $e_i$ functions are selected in block $i$. At a general smooth point their differentials are independent by separability. The corresponding coordinate hyperplanes through the point cut transversely. Thus the incidence projection to the space of hyperplane tuples is dominant, giving the assertion.

Let $\nu$ be the length of the scheme of the sliced equations at the generic point of $W$. In other words, localize the ambient coordinate ring at the prime ideal of $W$ in an affine chart and quotient by the sliced equations. The result is an Artinian local ring since $W$ is a component. Its length counts the simple factors in a composition series. We have
\[
 \nu\ge(\epsilon/s)^s\prod_{i=1}^l d_i^{a_i-\delta_i}.
\]
To see this, select a transcendence basis in the reverse order, with $\delta_i$ functions in block $i$. Pass to the rational function field of these coordinates and then to its algebraic closure. The generic point splits into isolated points in the remaining $s$ coordinates, with the same local length at each. This follows by extending a composition series, since the residue extension is finite separable. In the Taylor expansions at one such point every monomial of weighted order at most $\epsilon$ has zero coefficient. The ideal generated by the expansions is contained in the monomial ideal of terms of higher order. The monomials with exponent at most $\lfloor\epsilon d_i/s\rfloor$ in each remaining variable of block $i$ therefore survive independently, giving the bound.

Multihomogeneous B\'ezout with multiplicity \cite[Lemma 4]{Evertse} gives
\[
 \nu D_e\le \frac{s!}{\prod_i(a_i-e_i)!}\prod_i d_i^{a_i-e_i}.
\]
Thus, as in \cite[(4.11)]{Evertse}, summation by parts gives
\[
 1\le D_e\le (ls/\epsilon)^s\prod_i d_i^{\delta_i-e_i}
   =(ls/\epsilon)^s\prod_{i<l}(d_{i+1}/d_i)^{p_i+r_{i+1}-w}.
\]
Each exponent in the final product is at least one. Equality $p_i+r_{i+1}=w$ would force $W$ to equal the product of the two projections by irreducibility and equality of dimensions. Since $s\le lN\le2N(l-1)$, \eqref{eq:ratio} makes the upper bound strictly less than one. Only singleton intervals can remain.
\end{proof}

\subsection{A height estimate on a product of subvarieties}
For an irreducible product $U=\prod_i U_i$ put
\[
 b_i=\dim U_i,\quad b=\sum b_i,\quad
 G(U)=\prod_i\deg U_i,\qquad
 H_d(U)=\max_i\frac{d_i\hs(U_i)}{\deg U_i}.
\]
We keep the degrees in the following estimate because their ratios cancel over successive intersections.

\begin{lemma}\label{lem:relative}
Let $F$ have rational coefficients. Let $W=\prod_i W_i$ be an irreducible component of $U\cap Z_\sigma$ contained in $Z_{\sigma+\epsilon}$, with $\sigma\ge0$ and $0<\epsilon\le1$. Write $s_i=b_i-\dim W_i$, $s=\sum s_i\ge1$. Then
\begin{equation}\label{eq:rel}
 G(W)(1+H_d(W))\le
 (2mM/\epsilon)^{C s}G(U)
 \left(1+H_d(U)+\hs(F)+\sum_i d_i\right)
\end{equation}
for an absolute constant $C$. There is no smoothness hypothesis on the $U_i$.
\end{lemma}

\begin{proof}
Let $\mathcal L=\mathcal O(d_1,\ldots,d_m)$. Denote by $D(V)$ the degree and $h(V)$ the Faltings height with this polarization and the product metrics of \cite{Evertse}. By the multinomial formula and \cite[Lemma 8(ii)]{Evertse},
\begin{equation}\label{eq:metric}
 D(U)=\frac{b!}{\prod b_i!}\prod_i d_i^{b_i}G(U),
 \qquad
 \frac{h(U)}{D(U)}=\sum_i\frac{b+1}{b_i+1}
                   \frac{d_i\hs(U_i)}{\deg U_i}.
\end{equation}
The analogous formulas hold for $W$.

Use the restored multidegree equations defining $Z_\sigma$ as in Lemma~\ref{lem:split}. Cut $U$ successively by $s$ linear combinations of these equations, keeping at each step the components containing $W$ with their divisor multiplicities. Before the last cut none of the retained components lies in the base locus, since it would strictly contain $W$ inside $U\cap Z_\sigma$. At each step we can choose coefficients that are roots of unity avoiding identically zero restrictions to all retained components, by Zariski density. Start with primitive integral coefficients for $F$. Divided differentiation costs a factor at most $2^{\sum d_i}$ in the coefficient norm at infinity. Restoring multidegree by a fixed monomial does not change the coefficient norm. The number of restored equations is at most $\prod_i(n_i+1)^{2d_i}$ by counting derivatives and restoring monomials. Integrality at finite places and the triangle inequality at every embedding bound each cutting height by
\[
 A=\hs(F)+O\left(\log(2M)\sum_i d_i\right).
\]
If $\nu$ is the coefficient of $W$ after the last cut, the divisor degree identity and the height inequality \cite[Lemma 7(iii)--(iv)]{Evertse} give
\begin{equation}\label{eq:cuts}
 \nu D(W)\le D(U),\qquad
 \nu h(W)\le h(U)+s A D(U).
\end{equation}
At each step the degree cannot increase, the heights of discarded components are nonnegative, and the height increases by at most $A D(U)$.

\smallskip\noindent
\emph{Local multiplicity.}
We give details of the lower bound
\begin{equation}\label{eq:mult}
 \nu\ge(\epsilon/m)^s\prod_i d_i^{s_i}.
\end{equation}
Work in affine charts over $\Qa$. Write $R=\mathcal O_{U,W}$ for the local ring at the generic point of $W$ and $I=(f_1,\ldots,f_s)$ for the chosen cuts in this ring. They form a system of parameters by proper cutting along $W$. Write $\mathfrak m_i$ for the maximal ideal of $R_i=\mathcal O_{U_i,W_i}$ and for its extension to $R$.

For an ideal $I$ of finite colength in a local ring $R$ of dimension $s$, the Hilbert--Samuel multiplicity $e_I(R)$ is $s!$ times the leading coefficient of the eventual polynomial $\operatorname{length}(R/I^t)$ in $t$ \cite{Stacks}. We first show that $\nu\ge e_I(R)$. For clarity, if $J=(f_2,\ldots,f_s)$, filtration by powers of $f_1$ gives
\[
 \operatorname{length}(R/I^t)\le
 \sum_{j=1}^t\operatorname{length}\big((R/f_1R)/J^j(R/f_1R)\big).
\]
The term of the filtration coming from $f_1^{t-j}$ is a quotient of $(R/f_1R)/J^j(R/f_1R)$ by multiplication by $f_1^{t-j}$. Thus $e_I(R)\le e_J(R/f_1R)$ by leading coefficients. By the associativity formula \cite[Lemma 43.15.3]{Stacks}, the latter is the sum of the multiplicities of the remaining cuts on the top dimensional components, weighted by their generic lengths in the first divisor. Induct on the number of cuts, ending at a point of the local spectrum. This proves the inequality even when the intermediate schemes have embedded components.

Put $r_i(t)=\lfloor t\epsilon d_i/m\rfloor+1$. We claim
\[
 I^t\subseteq\sum_i\mathfrak m_i^{r_i(t)}.
\]
In each ambient block choose $\dim W_i$ affine coordinates forming a transcendence basis on $W_i$. Localize in these parameters and pass to an algebraic closure of their joint function field, localizing at a geometric point above the generic point of $W$. To see what happens to the block ideals, let $K_i$ be the field generated by the chosen parameters in block $i$, let $K$ be the joint parameter field and let $\Omega$ be its algebraic closure. In the block ring before localization at the geometric point, imposing the equations of $W_i$ gives the scalar extension of the finite separable field $\Qa(W_i)$ over $K_i$. Thus $\Qa(W_i)\otimes_{K_i}\Omega$ is a product of copies of $\Omega$. At our chosen point it becomes a single copy. In particular the remaining coordinates of that block minus their values at the point belong to the extended $\mathfrak m_i$. The map from $R$ to the new local ring is flat by field extension and localization, and faithfully flat since it is local. Before restriction to $U$ each $f_j$ has Taylor terms only of normalized order $>\epsilon$ at this point. Thus a Taylor monomial of a product of $t$ such equations has block orders $k_i$ satisfying $\sum_i k_i/d_i>t\epsilon$. Some $k_i$ exceeds $t\epsilon d_i/m$. Restrict to $U$ and descend the containment by faithful flatness.

The length of $R/\sum_i\mathfrak m_i^{r_i(t)}$ equals the product of the lengths of $R_i/\mathfrak m_i^{r_i(t)}$. To verify this, tensor composition series over $\Qa$ and localize at the product generic point. Each tensor of residue fields becomes the residue field of $R$ after this localization, by irreducibility of the product over $\Qa$. Consequently comparison of leading coefficients gives
\[
 e_I(R)\ge\frac{s!}{\prod_i s_i!}
       \prod_i e_{\mathfrak m_i}(R_i)(\epsilon d_i/m)^{s_i},
\]
which implies \eqref{eq:mult}. A zero dimensional factor contributes one.

\smallskip\noindent
\emph{Cancellation of degrees.}
By \eqref{eq:metric}, the factorial ratio in $D(U)/D(W)$ is
\[
 \frac{b!}{(b-s)!}\prod_i\frac{(b_i-s_i)!}{b_i!}\le M^s.
\]
Hence $D(U)/(\nu D(W))\le(mM/\epsilon)^sG(U)/G(W)$. Apply this to the sum of the inequalities \eqref{eq:cuts}, using
$H_d(W)\le h(W)/D(W)$ and $h(U)/D(U)\le m(M+1)H_d(U)$. This proves \eqref{eq:rel}.
\end{proof}

\subsection{Iterating the cuts}\label{sec:iteration}
Suppose we have the data in Lemma~\ref{lem:scales}. Choose positive integers $d_i\ge B^6$ with $d_i u_i=D$ independent of $i$, by using a sufficiently large common multiple of all $u_i$. This choice makes the local bound \eqref{eq:small} comparable across the blocks. A factor of cost $c$ used $d_i$ times gives a bound $2^{Dc}$, independent of $i$. Put
\[
 \Delta=B^{-6},\qquad
 \epsilon=\frac{\Delta}{2(M+1)^2},\qquad
 \theta_0=\frac{\mathfrak b}{u_1}.
\]
Here $M=O(B^3)$ and $N\le C_0B$. Since $\log(2mM/\epsilon)=O(\log B)$, \eqref{eq:scales} implies \eqref{eq:ratio} for large enough $C_r$. Also $\log(1/\theta_0)\ge(C_u-C_b)B^3\log B$.

Begin with $U_i=\PP^{a_i}$. At each stage we have an irreducible product $U=\prod_i U_i$ with $[x_i]\in U_i$. Put
\[
 \theta=\max\left(\theta_0,\max_i\frac{\hs(U_i)}{u_i\deg U_i}\right),
 \qquad
 \Phi(U)=G(U)\theta .
\]
Let $X_i$ be the union of the Galois conjugates of $U_i$, $X_*=\prod X_i$. Every conjugate contains $[x_i]$ by rationality of this point. All conjugates have the same degree and absolute height. The $X_i$ are defined over $\Q$ and have Zariski dense sets of algebraic points of height at most $2\theta u_i$ by Zhang's inequality. This uses $\theta u_i\ge \mathfrak b$. No field degree bound is required.

Sections~\ref{sec:jets} and~\ref{sec:poly} will show that whenever $\theta\le 2^{-B^3}$, there is a rational multihomogeneous polynomial $F\ne0$ of the prescribed degrees and a number $\Delta\le R\le2$ such that
\begin{equation}\label{eq:indices}
 \begin{aligned}
 \hs(F)&\le B^{C_1}\theta D,\\
 \ind_{([x_i])} F&>R,\\
 \ind_z F&\le R-\Delta\quad\text{for some }z\in X_* .
 \end{aligned}
\end{equation}
The constant is uniform in all the varieties and degrees. Replace each $U_i$ by a conjugate containing the corresponding coordinate of $z$. This preserves $\Phi$ and the incidences with $[x_i]$. We next obtain a proper subvariety of $U$ which is again a product.

Take $M+2$ equally spaced thresholds from $R-\Delta/2$ to $R$. Beginning at the top choose nested irreducible components of $U\cap Z_t$ containing $([x_i])$, enlarging as $t$ decreases. At two consecutive thresholds dimensions agree and hence the components are equal, say to $W$. It is proper in $U$ by the last part of \eqref{eq:indices}. Subdivide this interval into $M+1$ equal pieces of length $\epsilon$. Choose nested components of the \emph{ambient} $Z_t$ containing $W$ at these subdivision points. A repeated component $Y$ is a product by Lemma~\ref{lem:split}. At every intermediate threshold $W$ remains a component of $U\cap Z_t$, since it is contained in the upper locus and is a component at the lower endpoint. Thus $W$ is a component of $U\cap Y$, hence itself a product. In particular Lemma~\ref{lem:relative} applies on the chosen interval with the smaller spacing $\epsilon$.

Write $s=\dim U-\dim W\ge1$. The degree bound in the last paragraph of Lemma~\ref{lem:relative} gives $G(W)\le (mM/\epsilon)^sG(U)$. Since $H_d(U)\le D\theta$ and $\sum d_i\le mD/u_1$, \eqref{eq:rel} and \eqref{eq:indices} imply
\begin{equation}\label{eq:potential}
 \Phi(W)\le B^{C_2 s}\Phi(U).
\end{equation}
Here $\Phi(W)$ is the larger of $G(W)\theta_0$ and $G(W)H_d(W)/D$. This explains the use of normalized heights together with the product of degrees.

Replace $U$ by $W$ and repeat. Initially $\Phi=\theta_0$ for large $B$. The sum of the successive drops $s$ is at most $M$, so throughout this process
\[
 \theta\le\Phi\le B^{C_2 M}\theta_0\le 2^{-B^3}.
\]
Here $M\le (C_m+1)C_0B^3$ and we choose $C_u>C_b+C_2(C_m+1)C_0+1$. The exponent $C_2$ is independent of $C_u$ since the height construction uses only $\theta u_i\ge\mathfrak b$ and $\theta\le2^{-B^3}$. Consequently another strict drop is always possible, which contradicts nonnegativity of dimension. This proves Lemma~\ref{lem:scales} subject to \eqref{eq:indices}.

\section{Dimensions of spaces of derivatives}\label{sec:jets}
We seek a polynomial whose derivatives through order $R$ can be represented at each place by low cost monomials, and whose derivatives through order $R-\Delta$ are not all zero on $X_*$. The number of conditions at the first threshold must therefore be compared to the number of available coefficients at the second. We choose the threshold by averaging both dimensions with the same weights.

Let $V_i$ denote the space of linear forms in block $i$, $E_i=\Sym^{d_i}V_i$ and $E=\bigotimes_i E_i$. For $t\ge0$ let $J(t)$ be the quotient of $E$ by the subspace on which all derivatives of normalized order $\sum_i|\alpha_i|/d_i\le t$ vanish identically on $X_*$. The list of derivatives includes order zero. Write $q(t)=\dim J(t)$. These spaces are defined over $\Q$ by Galois invariance. We use derivatives in ambient homogeneous coordinates. Each derivative has a well-defined vanishing locus on the product.

By a basis monomial of degree $d_i$ at $v$ we mean $\prod_a L_{iav}^{j_a}$ with $j_a\ge0$ and $\sum_a j_a=d_i$. Its cost is $\sum_a j_a c_{iav}$. At a place $v$ a product of basis monomials in the $L_{iav}$ has normalized cost equal to the sum over $i$ of its cost in block $i$ divided by $d_i$. Ordinary monomials will mean monomials in the original variables.

\begin{lemma}\label{lem:jets}
There are $\Delta\le R\le2$ and real numbers $a_v$ with
\[
 \sum_{v\in S} a_v\le -3m\delta/4,\qquad
 q=q(R)\ll q',\quad q'=q(R-\Delta)>0,
\]
such that for each $v$ the basis monomials of normalized cost at most $a_v$ span a subspace of $J(R)$ of codimension at most $q'/(2s_0)$.
\end{lemma}

\begin{proof}
For each $i$ give $E_i$ the descending filtration $W_i(b)$ of polynomials with every derivative of order $<b$ vanishing identically on $X_i$. It starts at $E_i$ for $b=0$ and ends at zero for $b=d_i+1$. For each $v$ choose a basis simultaneously adapted to this filtration and to the increasing cost filtration. This is possible for two flags by choosing bases in successive intersections modulo the sum of the two previous intersections. Denote by $b(e)$ the order of such a basis element, so that $e\in W_i(b(e))\setminus W_i(b(e)+1)$, and by $w_v(e)$ its cost divided by $d_i$.

At a fixed $v$ the products $\otimes_i e_i$ with
\[
 T=\sum_i b(e_i)/d_i \le t
\]
give a basis of $J(t)$. For a direct verification, assign each dual basis vector the order of its corresponding primal vector. The dual of $E_i/W_i(b+1)$ is spanned over $\Qa$ by the derivative evaluations up to order $b$ on $X_i$. It has as basis the dual elements of order at most $b$ in the above indexing. The dual of $J(t)$ is the sum of the tensor products of these spaces over tuples $(b_i)$ with $\sum b_i/d_i\le t$, since a mixed derivative on a product of polynomials is the product of their derivatives, and the points of $X_*$ can be chosen independently in each factor. This proves the assertion. In particular counts by order alone are independent of $v$. A product of cost at most $a_v$ in this adapted basis is in the span of basis monomials of cost at most $a_v$, since each factor expands in monomials of no greater cost.

\subsection*{Exponential weighting}
Let $\lambda=B^6=\Delta^{-1}$. For each place choose the $e_i$ independently with probabilities proportional in block $i$ to $\exp(-\lambda b(e_i)/d_i)$. Write $Z$ for the product of the block normalizing sums. It is the same at every place. Define $\omega_{iv}=\mathbb E_v w_v(e_i)$. Then
\begin{equation}\label{eq:tilt}
 \sum_{v\in S}\omega_{iv}\le-\delta.
\end{equation}
Indeed, the decreasing weights on $b=0,\ldots,d_i$ are a nonnegative linear combination of the indicators $1_{b\le l}$, using successive differences and the last weight. For each prefix the elements of order $\le l$ project to a basis adapted to the cost filtration of $E_i/W_i(l+1)$. Its dimension is independent of $v$. By the symmetric power inequality of Section~\ref{sec:scales} the sum over $v$ of the normalized mean costs on this quotient is at most $-\delta$. The weights in the resulting convex combination are independent of $v$, proving \eqref{eq:tilt}.

Set $a_v=\sum_i\omega_{iv}+m\delta/(4s_0)$. These thresholds have the required sum. Since $|w_v(e_i)|\le C_0 B$, Hoeffding's inequality \cite{Hoeffding} gives, for a constant $c_1>0$,
\begin{equation}\label{eq:hoeff}
 \Pr_v\left\{\sum_i w_v(e_i)>a_v\right\}\le \exp(-c_1m/B^2).
\end{equation}

\subsection*{Returning to dimensions}
The probability of $T>1$ is $o(1)$. To check this, write $l_i=\lfloor d_i/\lambda\rfloor$. Derivatives up to order $l_i$ at even one point of $X_i$ have rank at least $\binom{l_i+n_i-1}{n_i-1}$ by an affine chart at that point. Their contribution to the block normalizing sum is at least $e^{-1}$ times this rank, where here $e$ denotes the base of the natural logarithm. The ratio of $\dim E_i$ to this rank is at most $(2\lambda)^{n_i-1}$, by the product formula for the binomial coefficients. Hence
\[
 \Pr_v(T>1)\le e^{-\lambda}\dim E/Z
 \le \exp(-\lambda+m+M\ln(2\lambda))=o(1).
\]
We sum over all possible thresholds with exponentially decreasing weights. This avoids a loss depending on the number of intervals. For $0\le j<\lambda$ set
\[
 R_j=(j+2)\Delta,\quad q_j=q(R_j),\quad q'_j=q(R_j-\Delta)
\]
and let $b_{vj}$ count products of order at most $R_j$ and cost greater than $a_v$ in the basis at $v$. For a product of order $T\le1$, its contribution to $\sum_j e^{-j}q'_j$ is at least $\exp(-\lambda T)$, using $j=\max(0,\lceil\lambda T\rceil-1)$. For every order $T$,
\[
 \sum_{0\le j<\lambda:\ T\le R_j}e^{-j}
 \le C_*\exp(-\lambda T),\qquad C_*=\frac{e^2}{1-e^{-1}} .
\]
Consequently
\[
 \sum_j e^{-j}q'_j\ge (1-o(1))Z,\qquad
 \sum_j e^{-j}\left(q_j+K_*\sum_v b_{vj}\right)
 \le C_* Z\left(1+K_*s_0\exp(-c_1m/B^2)\right).
\]
Take $K_*=8s_0 C_*$ and then choose $C_m$ in the definition of $m$ large enough that the parentheses are at most two. For large $B$ some $j$ satisfies
\[
 q_j+K_*\sum_v b_{vj}\le4 C_* q'_j .
\]
Set $R=R_j$. The low cost products among the basis elements of $J(R)$ give the required codimension bounds, and $q(R)/q(R-\Delta)$ is bounded independently of $B$.
\end{proof}

\section{The auxiliary polynomial}\label{sec:poly}
We construct \eqref{eq:indices}. We use separate coefficient vectors for the expansions at the different places. This avoids estimating denominators of change-of-basis matrices in spaces whose dimensions depend on the degrees.

\subsection{A rational linear system}
Choose $q'$ ordinary monomials whose images are a basis of $J(R-\Delta)$. Their images are independent in $J(R)$ as well. For each $v$ choose $g_v$ basis monomials in the $L_{iav}$ of normalized cost $\le a_v$ with independent images spanning the indicated subspace of $J(R)$ in Lemma~\ref{lem:jets}. Thus $g_v\ge q-q'/(2s_0)$. Use the $q'$ monomials for an unknown polynomial $F$ and the $g_v$ monomials for an unknown polynomial $F_v$. Impose the equations
\begin{equation}\label{eq:match}
 F=F_v \quad\text{in }J(R)\qquad(v\in S).
\end{equation}
The unknowns number $A=q'+\sum_v g_v$. There are at most $s_0q$ independent equations, so the rational solution space has dimension $r\ge q'/2$. The $s_0$ differences in \eqref{eq:match} define a linear map into $J(R)^{s_0}$. A nonzero solution has $F\ne0$ by the independence at every place. Moreover its image in $J(R-\Delta)$ is nonzero. This proves the last line of \eqref{eq:indices} for any such solution.

\subsection{Height of a solution}
Each equation in \eqref{eq:match} can be tested on all divided derivatives of normalized order at most $R$ at tuples of the dense sets of Section~\ref{sec:iteration}. A divided derivative is the coefficient of the corresponding monomial in the Taylor expansion. These tests span the row space over $\Qa$ by density. Every nonzero row has logarithmic projective height at most
\begin{equation}\label{eq:row}
 H_*=B^{O(1)}\theta D.
\end{equation}
Here are details uniform in the possibly very different $d_i$. In block $i$ clear the denominators of all entries of the given bases by one integer $b_i^*$, with $\log b_i^*\ll_S n_i^2 \mathfrak b$. After multiplying every row by $\prod_i(b_i^*)^{d_i}$, the coefficient polynomials of the evaluations have integral coefficients. Their logarithmic $\ell^1$ norms are bounded by
\[
 O_S\left(\sum_i d_i(n_i^2 \mathfrak b+\log(2n_i))\right)
\]
by multiplying linear forms and using the binomial bound $2^{d_i}$ for divided differentiation. For a fixed derivative every entry is homogeneous of the same degree $d_i-|\alpha_i|$ in the point of block $i$. The projective height of the row is therefore bounded by the preceding display plus $\sum_i d_i\hs(z_i)+\tfrac12\log A$ at a tuple $(z_i)$. Use $\hs(z_i)\le2\theta u_i$, $d_i u_i=D$, and
\[
 \log A\le\log(1+s_0)+\sum_i d_i\log n_i ,
 \qquad \theta\min_i u_i\ge \mathfrak b.
\]
These give \eqref{eq:row}.

Choose $A-r$ independent rows. The Euclidean Pl\"ucker height of their span in logarithmic units is at most $(A-r)H_*$ by the exterior product bound at every place. The row space is rational by Galois descent (or uniqueness of its reduced row echelon form), since each $X_i$ is Galois invariant and the coefficient variables refer to rational monomials. Its orthogonal complement has the same height by complementary minors. This step uses absolute heights even if the individual spanning rows are algebraic.

For a rational $r$-plane in $\Q^A$ the covolume of its lattice of integral points is the Euclidean norm of its primitive integral Pl\"ucker vector. This follows by taking a lattice basis and using saturation. Minkowski's first theorem in that plane therefore gives a nonzero integral solution with Euclidean norm of logarithm at most
\[
 O(\log(2A))+(A-r)H_*/r
 \le B^{O(1)}\theta D
\]
by $q/q'\ll1$. This proves the first line of \eqref{eq:indices}. In particular the logarithm of the largest absolute coefficient in any of the chosen expansions is $o(D)$ since $\theta\le 2^{-B^3}$.

\subsection{The product formula}
Consider any divided derivative of normalized order at most $R$ at $(x_i)$. Its value $z$ on $F$ equals its value on each $F_v$ by \eqref{eq:match}. Suppose $z\ne0$. Then $z$ is rational and integral outside $S$ by the ordinary integral coefficients of $F$ and integrality of the $x_i$ there.

At $v\in S$ evaluate using $F_v$. An undifferentiated basis monomial used in $F_v$ costs at most $D a_v$ in the logarithm of the local absolute value by \eqref{eq:small}. More precisely, in a Taylor term of order $\alpha$ we use \eqref{eq:small} only on the remaining factors. Removing $|\alpha_i|$ costs in block $i$ increases the upper bound by at most $C_0 B u_i|\alpha_i|$. The entries replacing those factors have logarithmic absolute values at most $\mathfrak b$ at any place. Hence
\[
 \log |z|_v\le D a_v+C_0 B D R+o(D).
\]
The extra coefficient costs are at most $\mathfrak b\sum_i d_i=o(D)$, and at infinity the sum of Taylor terms costs at most $\log A+\sum_i d_i\log(1+n_i)$ in addition to the coefficient bound. At finite places use the ultrametric inequality and integrality of the expansion coefficients. All the errors are uniform in the degrees. Summing gives
\[
 0\le\sum_{v\in S}\log |z|_v
 \le D\left(-3m\delta/4+s_0 C_0 B R+o(1)\right)<0
\]
for large $B$. Thus every such derivative vanishes. This is the middle line of \eqref{eq:indices}, completing the proof of Lemma~\ref{lem:scales}.

\section{From rational approximations to filtered spaces}\label{sec:reduce}
We now prove Proposition~\ref{prop:count}. The affine rank argument below specifies the dimension and height requirements in Lemma~\ref{lem:scales}. We first explain how to pass from a negative mean cost to semistable data.

\subsection{A subspace of least mean cost}
Suppose the specified bases of a space of dimension $l$ have bit bound $b\ge1$. There is a nonzero semistable rational subspace $U$ of mean cost at most that of the whole space, with a basis of bit bound
\begin{equation}\label{eq:subheight}
 2^{O_S(l^2\log(2l))}b.
\end{equation}
The same bound holds for suitably chosen bases adapted to each of its induced filtrations and for their coefficients in the original bases, enlarging the constant.

For details, minimize mean cost over nonzero subspaces over $\Qa$ and take the largest dimension among minimizers. The costs take only finitely many values. The total cost is submodular. At a place it equals the largest cost times dimension minus a nonnegative combination of dimensions of intersections with the lower flag spaces. Each intersection dimension is supermodular. Thus the sum of two minimizers is again a minimizer, by applying the minimum slope bound to the intersection (with total cost zero for the zero space). This gives uniqueness at maximal dimension, hence rationality by Galois invariance. The subspace is semistable by minimality.

On a Grassmann chart write the subspace by a matrix with identity pivot block and $r(l-r)$ remaining entries, where $r=\dim U$. Impose that its intersection dimensions with every flag space are at least their values at $U$. Any solution has mean cost at most that of $U$, hence is $U$ by uniqueness. These are rank conditions on concatenated matrices. Their minors give polynomials of degrees at most $l$ and coefficient bit bounds $O_S(l^{O(1)}b)$ after clearing denominators. Homogenize them. The point in the chart is an isolated common zero. Starting with projective space, intersect with a hypersurface that does not contain the current component through the point and retain a component through the point. There are at most $r(l-r)$ steps, since a positive dimensional component through the point cannot be contained in every hypersurface.

If $V$ is a component retained before one step and $W$ is retained after cutting by a nonzero form $f$ of degree $e\le l$, then $\deg W\le e\deg V$ and
\[
 \hs(W)\le e\hs(V)+\hs(f)\deg V
\]
by \cite[Lemma 7(iii)--(iv)]{Evertse} with the first line bundle $\mathcal O(e)$. The coefficient height is $O_S(l^{O(1)}b)$ by the degree and bit bounds. Iterating gives the sharper bit bound $2^{O_S((1+r(l-r))\log(2l))}b$ at the isolated rational point. Solving linear systems for nested bases of the intersections with the flags and for their coordinates in the given bases costs only polynomial factors in $l$ by minors. This proves \eqref{eq:subheight} and the sharper bound, including the case of a zero dimensional chart.

\subsection{The affine rank test}
Assume $j\ge C_u B^3\log B$ and select $N_0=\lceil K_1 B\rceil$ distinct centers satisfying \eqref{eq:approx} for one $y$, with $K_1$ a sufficiently large fixed constant chosen below. Write $u=u_j$, label the centers by $a$, and use $w_{av}=w_{\xi_a,v}$ as in Section~\ref{sec:count}. Put
\[
 d=(\xi_2-\xi_1,\ldots,\xi_{N_0}-\xi_1),\qquad
 f_1=0,\quad f_a(t)=t_{a-1}\quad (a>1).
\]
Thus $f_a(d)=\xi_a-\xi_1$ for every $a$. Start with $V=\Q^{N_0-1}$ and allow successive restrictions to rational subspaces containing $d$. Such a restriction leaves the values at $d$ unchanged but may introduce linear relations among the forms. For a nonempty sublist $A$ let $r(A)$ be the rank of the vectors $(1,f_a|_V)$ for $a\in A$, and let $m_v(A),M_v(A)$ be the minimum and maximum costs of a basis, the cost of a basis being the sum of its $w_{av}$ at that place. Set $r(\varnothing)=0$. Here a basis means a maximal linearly independent sublist of the augmented vectors. The initial coordinate $1$ ensures that linear dependence of these vectors is precisely affine dependence of the $f_a|_V$. For example, two distinct indices have rank two since the corresponding forms have distinct values at $d$.

Consider the inequalities
\begin{equation}\label{eq:test}
 \sum_v m_v(A)\ge \sum_v\min_{a\in A} w_{av}-(r(A)-1)/16
 \qquad(\varnothing\ne A).
\end{equation}
If one fails, put $l=r(A)-1\ge1$. In the $l$-dimensional space of differences of the forms in $A$ on $V$, take at each place a basis as follows. Start with a minimum cost affine basis including a lightest vertex, which exists by greedy selection. Subtract its lightest form from all the others. The resulting differences are a basis. Give each the weight of its nonbase vertex. Their mean cost over all places is less than $-1/16$ by failure of \eqref{eq:test}. Each difference $L$ of assigned cost $w$ satisfies
\[
 |L(d)|_v\le 2^{uw+1}.
\]
At infinity use the real errors from $y$, and at the finite places use $|\xi_a|_p\le2^{uw_{a,p}}$.

Apply the preceding least cost construction in this difference space, using one rational difference basis for coordinates. If every element of $U$ vanishes at $d$, cut $V$ by their common kernel and repeat. This strictly reduces dimension. Otherwise take coordinates $x$ given by evaluating a rational basis of $U$ at $d$. Multiply them by a common positive integer clearing the denominators of the basis in the original differences, so $x$ is integral outside $S$. In the corresponding coordinates use the linear forms given by the adapted bases of $U$ at each place. All forms in an adapted basis at cost $c$ are combinations of original differences of cost at most $c$ at that place.

Here are the size bounds in this procedure. With a basis matrix of $V$ of bit bound $b$, changes of difference basis, solving linear systems and clearing denominators increase $b$ by only a factor $O_S(N_0^{O(1)})$ for a fixed number of operations, by minors. At a stage involving a minimizing subspace of dimension $r'$ the sharper estimate following \eqref{eq:subheight} bounds the growth factor by $2^{O_S((1+r'N_0)\log(2N_0))}$. A cut drops $\dim V$ by $r'$ since the selected forms are independent on $V$. The sum of these $r'$, including the last uncut space, is at most $N_0-1$. Thus all the necessary bit bounds, including those for expressing adapted forms and clearing denominators, are at most
\[
 2^{O_S(N_0^2\log(2N_0))}\le\mathfrak b
\]
for large $B$, with $K_1$ fixed. We may take $C_b=1$ in Lemma~\ref{lem:scales}. Choose $C_u>2$. More explicitly, if $D_0$ clears the denominators of the basis and $L$ is an adapted form of cost $c$, its value at the scaled vector is a sum of at most $N_0$ original difference values with coefficients multiplied by $D_0$. All the coefficients before multiplication and $D_0$ have bit bound $\mathfrak b$. Consequently
\[
 |L(x)|_v\le N_0\,2^{uc+1+2\mathfrak b}.
\]
Since $u\ge 2^{C_u B^3\log B}$, this gives \eqref{eq:small} on adding $1/(64s_0)$ to every cost, at every place. This shift preserves semistability and leaves mean cost at most $-1/32$. Dimension one is impossible since the product formula for the nonzero coordinate of $x$ gives a nonnegative sum of its logarithmic absolute values in $S$, and the logarithmic costs of its nonzero scalar coefficients in the local forms are $O_S(\mathfrak b)=o(u)$. We have therefore obtained the data of Lemma~\ref{lem:scales}, with $\delta=1/32$ and a fixed $C_0$ depending on the chosen primes and $K_1$.

\subsection{If all rank tests hold}
It remains to rule out termination with \eqref{eq:test} for every sublist. In this part all implicit constants are independent of $K_1$. The lower threshold for $B$ may still depend on $K_1$.

Write $r=r(A)$, and let $L$ be the largest coordinate range of the $w_a$ in $A$, including infinity. The sum over places of the costs of any one basis is at most $-3r/4$. Thus \eqref{eq:test} and the lower bound $-O_k(B)$ for the sum of the minima imply $r\ll_k B$. Taking a maximizing basis at $v$ and using the minimum at all other places gives
\begin{equation}\label{eq:excess}
 M_v(A)-m_v(A)\le -3r/4-\sum_s m_s(A)\le 2+s_0 L.
\end{equation}
The last bound uses that the coordinate minima have sum at least $-2-s_0 L$.

If $A'\subset A$ has the same rank, then for every $v$ and all sufficiently large $B$,
\begin{equation}\label{eq:max}
 \max_{a\in A}w_{av}\le\max_{a\in A'}w_{av}+1/(8s_0).
\end{equation}
To prove this, express a vertex as an affine combination of a basis in $A'$. The coefficients have bit size $o(u)$ by the same bounds as above. Evaluating at $d$ gives the same affine relation among the $\xi_a$ and hence among the $\xi_a-y$. Use the latter at infinity and the former at finite places. The cost of summing at most $N_0$ terms is $o(u)$ in the logarithm. At a prime where the left maximum is positive, it is attained at a fraction with denominator divisible by that prime, for which the bound $|\xi_a|_p\le2^{uw_{a,p}}$ is an equality. If the left maximum is zero there is nothing to show.

For $L\le4$ the list has bounded cardinality by \eqref{eq:sep}. If $L>4$, split $A$ into a bounded number of nonempty pieces of coordinate ranges at most $L/(8s_0)$, with sum of ranks at most $r+O_k(1)$. To this end put $A_{<t}=\{a\in A:w_{av}<t\}$ and $A_{\ge t}=A\setminus A_{<t}$. A cut at $t$ in coordinate $v$ satisfies
\[
 \int_\R\big(r(A_{<t})+r(A_{\ge t})-r\big)\,dt=M_v(A)-m_v(A).
\]
A greedy basis in increasing order contains $r(A_{<t})$ vertices below $t$, whereas one in decreasing order contains $r-r(A_{\ge t})$ there. Integrating the difference of the counts gives the difference of the two basis costs.  Repeatedly cut a range still longer than $L/(8s_0)$ in its middle third. By \eqref{eq:excess} applied to the current piece there is a cut with rank excess $O_k(1)$. On each path each coordinate is cut only $O_k(1)$ times, giving the asserted bounds.

Every final piece has rank strictly below $r$. Otherwise by \eqref{eq:max} each of its vertices lies within $L/(8s_0)+1/(8s_0)$ of the parent maximum in each coordinate. The sum of these maxima is at least $-2+L$, by taking a vertex at the minimum of a longest coordinate. The vertex would have weight sum at least $-2+7L/8-1/8>-3/4$.

For precision let $C\ge2$ be an integer bounding both the number of children and the additive rank excess. Lists of rank at most $C$ have bounded size $A_0=A_0(k)$ by the strict rank drop and separation. For $r>C$ the cardinality is at most $K(r-C)$ by induction, taking $K\ge C A_0$ large enough for the bounded range case. With zero or one child of rank above $C$, use the small child bound and the strict drop. With $b\ge2$ large children and $s$ small children, the sum of $r_i-C$ over large children is at most $r+C-s-bC\le r-C-s$, leaving room for the small children. Hence $|A|\ll_k r(A)$ in all cases. Applying this to the entire list gives $N_0\ll_k B$, impossible for a sufficiently large fixed $K_1$.

\subsection{Counting the scales}
Fix $K_1$ larger than the constant in the last cardinality bound. With $C_0$ chosen for this value of $K_1$, take the constants in Lemma~\ref{lem:scales}. Every index $j\ge C_u B^3\log B$ with $M_j(B)\ge N_0$ supplies data for that lemma. Select the least such index still available and discard the next $\lceil C_r B\log B\rceil$ indices to its right. Repeat. The scales selected satisfy \eqref{eq:scales}, so fewer than $m$ indices are selected. Including the initial range, the count is
\[
 O\big(B^3\log B + m(1+B\log B)\big)=O(B^3\log B).
\]
This proves Proposition~\ref{prop:count}.

\section*{Further questions}
The summation in \eqref{eq:sum} is the point where we use five independent directions. With four directions it would suffice to replace the right hand side of \eqref{eq:exc} by a function $f(B)$ with $\sum_{r\ge1}2^{-3r}f(2^r)<\infty$. Two terms of order $B^3\log B$ enter the present proof. One comes from the total dimension in \eqref{eq:potential}, the other from selecting $O(B^2)$ scales separated by $O(B\log B)$ dyadic steps. The additional prime in Theorem~\ref{thm:kaz} serves a different purpose. It allows the prime supports in Proposition~\ref{prop:families} to have empty intersection.

Theorem~\ref{thm:distal} rules out a distal natural extension for a nonatomic measure ergodic for the semigroup action. To establish measure rigidity, it remains to exclude a nonatomic invariant probability measure that is ergodic for this action, has a nondistal natural extension and has zero entropy for every generator. The Fourier bound in Corollary~\ref{cor:energy} alone does not imply that the nonzero Fourier coefficients vanish.

\section*{Disclosure of AI assistance}
OpenAI's ChatGPT was used extensively in the mathematical development and preparation of this manuscript. Its contributions included suggesting statements and proof strategies, developing the arguments on rational approximation and on products of projective varieties, deriving applications, searching for related work, checking calculations, and drafting and revising the \LaTeX{} text. Earlier exploratory work on the project included discussions with Claude and Astra. The article has been verified by the author.

\end{document}